\documentclass[11pt]{article}

\usepackage[a4paper, margin=1in]{geometry}

\usepackage{amsmath, amssymb, amsfonts}
\usepackage{braket}
\usepackage{mathtools}

\usepackage{graphicx}
\usepackage{subcaption}
\usepackage{float}
\usepackage{tikz}
\usepackage{xcolor}
\usepackage{booktabs}

\usepackage{hyperref}
\hypersetup{
    colorlinks=true,
    linkcolor=blue!60!black,
    citecolor=green!50!black,
    urlcolor=blue!60!black,
}

\usepackage{amsthm}
\newtheorem{proposition}{Proposition}[section]
\newtheorem{theorem}{Theorem}[section]

\newtheorem{remark}{Remark}[section]
\theoremstyle{definition}
\newtheorem{definition}{Definition}[section]
\newtheorem{example}{Example}[section]

\usepackage{setspace}
\usepackage{microtype}

\usepackage{fancyhdr}
\title{Fock--lattice cellular automata and the friendship paradox in chemical reaction networks}
\author{Abraham Reyes-Vel\'azquez%
\thanks{Department of Mathematics, The University of Manchester, Oxford Road, Manchester M13 9PL, United Kingdom. E-mail: abrahamrafael.reyesvelazquez@manchester.ac.uk}%
}
\date{December 2026}

\begin{document}
\maketitle

\begin{abstract}
Chemical reaction networks at finite copy number are described exactly by the chemical master equation. We introduce the Fock--lattice cellular automaton (FLCA), an exact operator formulation of the chemical master equation on a finite Fock lattice \(\mathcal{F}_{\leq N}\). States are symmetrised occupation-number configurations whose inner product carries the multinomial coefficient; dual coefficient and basis ladder operators generate the transitions between them. From a single generator \(\mathbf{G}\) we derive the chemical master equation and its adjoint, Gillespie's stochastic simulation algorithm, finite-state projection, and the deterministic rate equations in the thermodynamic limit. The graph structure of \(\mathbf{G}\) yields a chemical-reaction-network analogue of the friendship paradox: trajectory-based methods preferentially sample high-flux regions and under-resolve low-flux tails. The FLCA propagates the full probability distribution by a local Euler update \(\mathbf{I}+\mathbf{G}\Delta t\), thereby making these tail probabilities accessible. The companion Python package \texttt{crnsim} implements the formalism and is used for all numerical examples.
\end{abstract}

\section{Introduction}
Chemical reaction networks (CRNs) govern dynamics in systems ranging from chemical kinetics to biological population processes. At mesoscopic scales, where molecular counts are finite and fluctuations are significant, the evolution of such systems is described by the chemical master equation (CME), which governs the time-evolution of the probability distribution over discrete states. While conceptually simple and exact in principle, the CME poses substantial analytical and computational challenges: explicit solutions are known only for very simple systems, and its state space grows combinatorially with particle numbers.

Traditional approaches to the CME fall into several categories. Analytical methods, such as the Doi--Peliti second-quantization formalism \cite{doi1976second,peliti1985path,mattis1998,baez2012,weber2017}, recast the dynamics using creation and annihilation operators acting on a Fock space, yielding path-integral representations and field-theoretic techniques akin to quantum many-body theory. A complementary analytical route is to take the mean-field limit, yielding the deterministic rate equations \cite{kurtz1970,kurtz1972}. Numerical approaches include direct integration of the probability vector when the state space is small \cite{gardiner2004handbook}, the Monte Carlo stochastic simulation algorithm (SSA) that generates sample trajectories \cite{gillespie1977exact,gibson2000,gillespie2007stochastic}, and the finite state projection algorithm (FSP) \cite{munsky2006finite}. Despite this diversity of methods, a transparent representation of probability flow that respects the finite nature of particle populations, and makes the action of reaction operators explicit, remains underdeveloped.

In this work, we introduce the Fock--Lattice Cellular Automaton (FLCA) framework, an exact operator representation of the CME on a finite configuration lattice. The lattice, which we term a \emph{Fock lattice}, is the finite set \(\mathcal{F}_{\leq N}\) of non-negative integer vectors \(\mathbf{n}=(n_1,\dots,n_M)\) satisfying \(\sum_{\omega} n_\omega \le N\). Each site \(\mathbf{n}\) corresponds to a chemical configuration, and its state variable is the probability \(\Psi_t(\mathbf{n})\) of finding the system in that configuration at time \(t\). State vectors \(\ket{\boldsymbol{\Psi}(t)}\) are constructed as weighted superpositions of the basis vectors \(\{\ket{\mathbf{e}_{\mathbf{n}}}\}_{\mathbf{n} \in \mathcal{F}_{\leq N}}\). We build the state space from first principles, starting from single-particle configurations and progressing through symmetrised multi-particle states to the occupation number representation.

We then introduce dual sets of raising and lowering operators: coefficient operators acting on probability coefficients, and basis operators acting on Fock-space basis vectors. We derive their complete operation rules, adjoints, and normal-ordered products. Our operator algebra differs from the Doi--Peliti construction in that the inner product on the occupation number basis carries the state occupation multiplicity directly, so that the multinomial probability appears automatically upon projection. With this algebra, each chemical reaction corresponds to a reaction operator that transfers probability between lattice sites. From the resulting generator \(\mathbf{G}\), we derive the chemical master equation, the Kolmogorov forward and backward equations, the graph structure of the reaction network, Gillespie's stochastic simulation algorithm, finite-state projection, and the mean-field rate equations within a single operator framework.

The graph structure of \(\mathbf{G}\) also reveals a chemical-reaction-network analogue of the \emph{friendship paradox} \cite{feld1991,lerman2016}: along any trajectory, whether stochastic or deterministic, the states visited are biased toward high-flux regions of the lattice, leaving the low-flux tails of the stationary distribution effectively inaccessible. The FLCA addresses this limitation by propagating the full probability distribution over the lattice via the Perron--Frobenius operator \(\exp(\mathbf{G}t)\), including the low-flux tails.

The paper is organised as follows. Section~\ref{sec:operator-algebra} develops the Fock lattice, the graded measure functions, and the coefficient/basis operator algebras. Section~\ref{sec:crn} uses this algebra to formulate CRNs and to derive the stochastic and macroscopic dynamics. Section~\ref{sec:numerical} describes the \texttt{crnsim} package and illustrates the formalism on the birth--death process and the SIR model. Section~\ref{sec:conclusions} summarises the results and outlines future directions. Appendices contain the detailed derivations.

\section{Fock lattices and the operator algebra}
\label{sec:operator-algebra}

This section fixes the finite configuration space and the operator algebra used throughout the paper. We construct the occupation-number basis from an underlying single-particle probability space, define the graded measure functions \(\Psi_t^{(k)}(\mathbf n)\), and introduce the dual coefficient and basis ladder operators. The main text contains the definitions and the statements of the key structural results; the longer derivations are collected in Appendices~\ref{app:symmetrisation}--\ref{app:reaction-matrix}.

\subsection{Occupation-number states and Fock lattices}
\label{sec:occupation-states}

We begin by considering a single particle which, at a given time \(t\), can be found in one of \(M\) configurations. A priori, we have no knowledge of the particle's definite configuration; our description of the system must therefore be entirely probabilistic. We represent the possible configurations as basis vectors in an \(M\)-dimensional Hilbert space, and let a single vector in this space encode the probability distribution. We then construct the Hilbert space for an ensemble of \(N\) independent and identically distributed particles. Symmetrising over physically equivalent states leads to an occupation-number representation. The full step-by-step derivation is given in Appendix~\ref{app:symmetrisation}; the main definitions and results are summarised here.

\subsubsection{Single-particle probability space}
Let
\[
    \Omega=\{1,2,\dots,M\}
\]
be the finite set of single-particle configurations, and let \(\mathcal P(\Omega)\) denote its power set. A single-particle probability distribution is a measure
\[
    \mu_t:\mathcal P(\Omega)\to[0,1],
    \qquad
    \mu_t(A)=\sum_{\omega\in A}p_\omega(t),
\]
where
\[
    p_\omega(t)=\mu_t(\{\omega\})
\]
is the probability mass function, satisfying
\[
    p_\omega(t)\ge0,
    \qquad
    \sum_{\omega=1}^{M}p_\omega(t)=1.
\]
Thus \((\Omega,\mathcal P(\Omega),\mu_t)\) is a finite probability space. A real-valued observable on this space is a measurable function
\[
    f:\Omega\to\mathbb R,
\]
whose expectation is
\[
    \mathbb E_{\mu_t}[f]
    =
    \sum_{\omega=1}^{M}f(\omega)p_\omega(t).
\]

To represent the distribution geometrically, introduce the single-particle Hilbert space \(\mathcal H\simeq\mathbb R^M\) with standard inner product
\[
    \braket{\mathbf x|\mathbf y}
    =
    \sum_{\omega=1}^{M}x_\omega y_\omega.
\]
Let \(\{\ket{\mathbf e_\omega}\}_{\omega=1}^M\) be the standard orthonormal basis of \(\mathcal H\). The single-particle state vector assigned to \(\mu_t\) is
\[
    \ket{\mathbf p(t)}
    =
    \sum_{\omega=1}^{M}p_\omega(t)\ket{\mathbf e_\omega}.
\]
Since the coefficients are non-negative and sum to one, \(\ket{\mathbf p(t)}\) is a convex combination of the basis vectors. The probability of configuration \(\omega\) is recovered by projection,
\[
    \braket{\mathbf e_\omega|\mathbf p(t)}
    =
    p_\omega(t).
\]
If \(\mathbf 1_\Omega=\sum_{\omega}\ket{\mathbf e_\omega}\) denotes the all-ones vector, then normalisation reads
\[
    \braket{\mathbf 1_\Omega|\mathbf p(t)}
    =
    \sum_\omega p_\omega(t)
    =
    1.
\]

\subsubsection{Labelled multi-particle states}

Now consider \(N\) labelled particles, each described by the same single-particle probability space. The joint configuration space is the Cartesian product
\[
    \Omega^N
    =
    \underbrace{\Omega\times\cdots\times\Omega}_{N\text{ factors}},
\]
with power set \(\mathcal P(\Omega^N)\). The joint probability measure is the \(N\)-fold product measure
\[
    \mu_t^{\otimes N}:
    \mathcal P(\Omega^N)\to[0,1],
\]
whose mass function is
\[
    p_{\boldsymbol\omega}(t)
    =
    \prod_{i=1}^{N}p_{\omega_i}(t),
    \qquad
    \boldsymbol\omega=(\omega_1,\dots,\omega_N)\in\Omega^N.
\]
Thus \((\Omega^N,\mathcal P(\Omega^N),\mu_t^{\otimes N})\) is a finite product probability space.

The corresponding labelled state vector is the tensor product
\[
    \ket{\mathbf p^{\otimes N}(t)}
    =
    \bigotimes_{i=1}^{N}\ket{\mathbf p(t)}
    =
    \sum_{\boldsymbol\omega\in\Omega^N}
    p_{\boldsymbol\omega}(t)
    \ket{\mathbf e_{\boldsymbol\omega}},
\]
where
\[
    \ket{\mathbf e_{\boldsymbol\omega}}
    =
    \ket{\mathbf e_{\omega_1}}\otimes\ket{\mathbf e_{\omega_2}}\otimes\cdots\otimes\ket{\mathbf e_{\omega_N}},
    \qquad
    \braket{\mathbf e_{\boldsymbol\omega'}|\mathbf e_{\boldsymbol\omega}}
    =
    \delta_{\boldsymbol\omega',\boldsymbol\omega}.
\]

\subsubsection{Symmetrisation and occupation numbers}

For indistinguishable particles, only symmetric superpositions are physical. The symmetrisation operator is
\[
    \mathcal S[\ket{\mathbf e_{\boldsymbol\omega}}]
    =
    \frac{1}{N!}
    \sum_{\pi\in\mathrm{Sym}_N}
    \ket{\mathbf e_{\pi[\boldsymbol\omega]}},
\]
where \(\mathrm{Sym}_N\) is the symmetric group on \(N\) labels and
\[
    \pi[\boldsymbol\omega]
    =
    (\omega_{\pi(1)},\dots,\omega_{\pi(N)}).
\]
Applying \(\mathcal S\) to \(\ket{\mathbf p^{\otimes N}(t)}\) gives the symmetrised state
\[
    \ket{\mathbf p_{\mathrm{Sym}}^{(N)}(t)}
    =
    \mathcal S\left[\ket{\mathbf p^{\otimes N}(t)}\right].
\]

The symmetrised state is most conveniently expressed in terms of occupation numbers. Define the measurable function
\[
    \mathbf n:\Omega^N\to\mathbb Z_{\ge0}^M,
    \qquad
    \mathbf n(\boldsymbol\omega)
    =
    (n_1(\boldsymbol\omega),\dots,n_M(\boldsymbol\omega)),
\]
where
\[
    n_\omega(\boldsymbol\omega)
    =
    \bigl|
    \{i\in\{1,\dots,N\}:\omega_i=\omega\}
    \bigr|.
\]
Thus \(\mathbf n\) counts how many particles occupy each single-particle configuration. It is invariant under permutations,
\[
    \mathbf n(\pi[\boldsymbol\omega])
    =
    \mathbf n(\boldsymbol\omega)
    \qquad
    \text{for all } \pi\in\mathrm{Sym}_N.
\]
For each \(\mathbf n\in\mathbb Z_{\ge0}^M\) with \(|\mathbf n|=\sum_\omega n_\omega=N\), the orbit \cite{armstrong1988groups}
\[
    \widetilde{\boldsymbol\omega}_{\mathbf n}
    =
    \{\boldsymbol\omega\in\Omega^N:\mathbf n(\boldsymbol\omega)=\mathbf n\}
\]
collects all labelled configurations with the same occupation numbers. Its size is the multinomial coefficient
\[
    |\widetilde{\boldsymbol\omega}_{\mathbf n}|
    =
    \frac{N!}{\prod_{\omega=1}^{M}n_\omega!}.
\]
The symmetrised state can now be reorganised as a weighted superposition over orbits, with coefficients that are precisely the multinomial probabilities. The full derivation is given in Appendix~\ref{app:symmetrisation}; the essential result is the following definition and proposition.

\subsubsection{Occupation-number basis and inner product}

\begin{definition}[Occupation-number basis]
\label{def:occ-basis}
For each \(\mathbf n\in\mathbb Z_{\ge0}^{M}\) with \(|\mathbf n|=N\), define the unnormalised occupation-number ket
\[
    \ket{\mathbf e_{\mathbf n}}
    =
    \sum_{\boldsymbol\omega\in\widetilde{\boldsymbol\omega}_{\mathbf n}}
    \ket{\mathbf e_{\boldsymbol\omega}}.
\]
We write \(\ket{\mathbf e_{\mathbf n}^{(k)}}\) when the total particle number \(k=|\mathbf n|\) is made explicit.
\end{definition}

\begin{proposition}[Occupation-number inner product]
\label{prop:occ-inner-product}
For \(\mathbf n,\mathbf n'\in\mathbb Z_{\ge0}^M\) with \(k=|\mathbf n|\) and \(k'=|\mathbf n'|\),
\[
    \braket{\mathbf e_{\mathbf n'}^{(k')}|\mathbf e_{\mathbf n}^{(k)}}
    =
    \frac{k!}{\prod_{\omega=1}^{M}n_\omega!}
    \,\delta_{\mathbf n',\mathbf n}\,\delta_{k',k}.
\]
\end{proposition}

\begin{proof}[Proof sketch]
The full computation is given in Appendix~\ref{app:symmetrisation}. In outline, the labelled basis is orthonormal, so the inner product of occupation-number kets is the size of their intersection, which is zero unless the occupation vectors agree and equals the orbit size when they agree.
\end{proof}

\begin{remark}[Comparison with Doi--Peliti]
\label{rem:doi-peliti}
In the standard Doi--Peliti formalism the exclusive scalar product is
\[
    \braket{n|m}=n!\,\delta_{n,m},
\]
whereas the inner product of Proposition~\ref{prop:occ-inner-product} is the multinomial coefficient \(k!/\prod_\omega n_\omega!\). For a single species, \(M=1\), the inner product reduces to
\[
    \braket{e_n|e_m}
    =
    \delta_{n,m},
\]
so the basis is orthonormal. This distinction signals that the construction presented here is not merely a relabelling of Doi--Peliti.
\end{remark}

\subsubsection{Fock lattices and graded measure functions}

The full finite space for a CRN with at most \(N\) particles is the direct sum over sectors with fixed total particle number:
\[
    \mathcal F_{\leq N}
    =
    \bigcup_{k=0}^{N}
    \mathcal F_k,
    \qquad
    \mathcal F_k
    =
    \left\{
        \mathbf n\in\mathbb Z_{\ge0}^{M}
        :
        |\mathbf n|=k
    \right\}.
\]
The dimension is
\begin{equation}
    |\mathcal F_{\leq N}|
    =
    \sum_{k=0}^{N}\binom{k+M-1}{M-1}
    =
    \binom{N+M}{N}.
\end{equation}

\begin{definition}[State vector and graded measure]
\label{def:state-vector}
Let \(p_\omega(t)\) be time-dependent single-particle probabilities, \(\sum_{\omega=1}^{M}p_\omega(t)=1\), \(p_\omega(t)\ge0\). For each sector \(k\), define the sector state
\[
    \ket{\mathbf p^{(k)}(t)}
    =
    \sum_{\mathbf n\in\mathcal F_k}
    p^{(k)}(\mathbf n)\,\ket{\mathbf e_{\mathbf n}^{(k)}},
    \qquad
    p^{(k)}(\mathbf n)
    =
    \prod_{\omega=1}^{M}[p_\omega(t)]^{n_\omega}.
\]
The full state vector on \(\mathcal F_{\leq N}\) (See Appendix~\ref{app:symmetrisation}) is
\begin{equation}
    \ket{\boldsymbol\Psi(t)}
    =
    \frac{1}{N+1}\bigoplus_{k=0}^{N}\ket{\mathbf p^{(k)}(t)}
    =
    \frac{1}{N+1}\sum_{\mathbf n\in\mathcal F_{\leq N}}
    p^{(k(\mathbf n))}(\mathbf n)\,\ket{\mathbf e_{\mathbf n}^{(k(\mathbf n))}},
    \label{eq:state-vector}
\end{equation}
where \(k(\mathbf n)=|\mathbf n|\). The graded measure function is
\begin{equation}
    \Psi_t^{(k)}(\mathbf n)
    =
    \braket{\mathbf e_{\mathbf n}^{(k)}|\boldsymbol\Psi(t)}
    =
    \frac{1}{N+1}
    \frac{k!}{\prod_{\omega=1}^{M}n_\omega!}
    \prod_{\omega=1}^{M}[p_\omega(t)]^{n_\omega},
    \qquad
    k=|\mathbf n|.
    \label{eq:graded-measure}
\end{equation}
\end{definition}

The all-ones vector in \(\mathcal F_{\leq N}\) is
\begin{equation}
    \ket{\mathbf 1_{|\mathcal F_{\leq N}|}}
    =
    \sum_{\mathbf n\in\mathcal F_{\leq N}}
    \ket{\mathbf e_{\mathbf n}^{(k(\mathbf n))}}.
\end{equation}
Using the inner product of Proposition~\ref{prop:occ-inner-product}, the normalisation of the graded measure follows from the multinomial normalisation on each sector:
\[
    \braket{\mathbf 1_{|\mathcal F_{\leq N}|}|\boldsymbol\Psi(t)}
    =
    \sum_{\mathbf n\in\mathcal F_{\leq N}}
    \Psi_t^{(k(\mathbf n))}(\mathbf n)
    =
    \frac{1}{N+1}
    \sum_{k=0}^{N}
    \sum_{\mathbf n\in\mathcal F_k}
    P_{\mathbf n}^{(k)}(t),
\]
where
\[
    P_{\mathbf n}^{(k)}(t)
    =
    \frac{k!}{\prod_{\omega=1}^{M}n_\omega!}
    \prod_{\omega=1}^{M}[p_\omega(t)]^{n_\omega}
\]
is the standard multinomial distribution on \(\mathcal F_k\), satisfying \(\sum_{\mathbf n\in\mathcal F_k}P_{\mathbf n}^{(k)}(t)=1\) for each fixed \(k\). Therefore
\[
    \braket{\mathbf 1_{|\mathcal F_{\leq N}|}|\boldsymbol\Psi(t)}
    =
    \frac{1}{N+1}\sum_{k=0}^{N}1
    =
    1.
\]
Thus \(\Psi_t^{(k)}(\mathbf n)\) is a probability distribution with respect to the counting measure on \(\mathcal F_{\leq N}\), and the factor \(1/(N+1)\) is a uniform normalisation over sectors.

\subsubsection{Fock lattice as a configuration lattice}

The Fock space \(\mathcal F_{\leq N}\) can be viewed as a configuration lattice: each cell corresponds to a unique occupation vector. Over this lattice, the graded measure defines a probability distribution \(\{\Psi_t(\mathbf n)\}\). Population changes are then encoded as operators acting on this lattice, which we develop in the next subsection.

\begin{figure}[H]
  \centering
  \begin{tikzpicture}[scale=0.8]
    \def\prob{{0.2000, 0.1000, 0.0500, 0.0250, 0.0125,
               0.1000, 0.1000, 0.0750, 0.0500, 0.0000,
               0.0500, 0.0750, 0.0750, 0.0000, 0.0000,
               0.0250, 0.0500, 0.0000, 0.0000, 0.0000,
               0.0125, 0.0000, 0.0000, 0.0000, 0.0000}}
    \def\ratprob{{"1/5" ,  "1/10", "1/20", "1/40", "1/80",
                  "1/10",  "2/20", "3/40", "4/80",   "0" ,
                  "1/20",  "3/40", "6/80",   "0" ,   "0" ,
                  "1/40",  "4/80",   "0" ,   "0" ,   "0" ,
                  "1/80",    "0" ,   "0" ,   "0" ,   "0" }}
    \foreach \x in {0,...,4}
      \foreach \y in {0,...,4} {
        \pgfmathtruncatemacro{\i}{\x + 5*\y}
        \pgfmathsetmacro{\p}{\prob[\i]}
        \pgfmathsetmacro{\shade}{250*\p}
        \pgfmathparse{\ratprob[\i]}
        \edef\rlabel{\pgfmathresult}
        \fill[violet!\shade] (\x,-\y) rectangle ++(1,-1);
        \node at (\x+0.5,-\y-0.5) {\scriptsize $\rlabel$};
      }
    \draw[step=1,black,thick] (0,-5) grid (5,0);
    \foreach \x in {0,...,4}
      \node[below] at (\x+0.5, -5.1) {\x};
    \foreach \y [evaluate=\y as \label using int(4 - \y)] in {0,...,4}
      \node[left] at (-0.1, -5+\y+0.5) {\label};
    \node[below=1em] at (2.5, -5.5) {\( n_1 \)};
    \node[rotate=90] at (-1, -2.5) {\( n_2 \)};
  \end{tikzpicture}
  \caption{Example of a probability distribution over the Fock lattice \(\mathcal{F}_{\leq 4}\) for \(M=2\). The label and colour intensity of each cell represent the probability weight \(\Psi_t(\mathbf n)\). The lattice has a triangular form since cells where \(n_1+n_2>N\) correspond to forbidden states. The Fock space \(\mathcal{F}_{\leq 4}\) has dimension \(\binom{6}{4}=15\).}
  \label{fig:probability-lattice}
\end{figure}
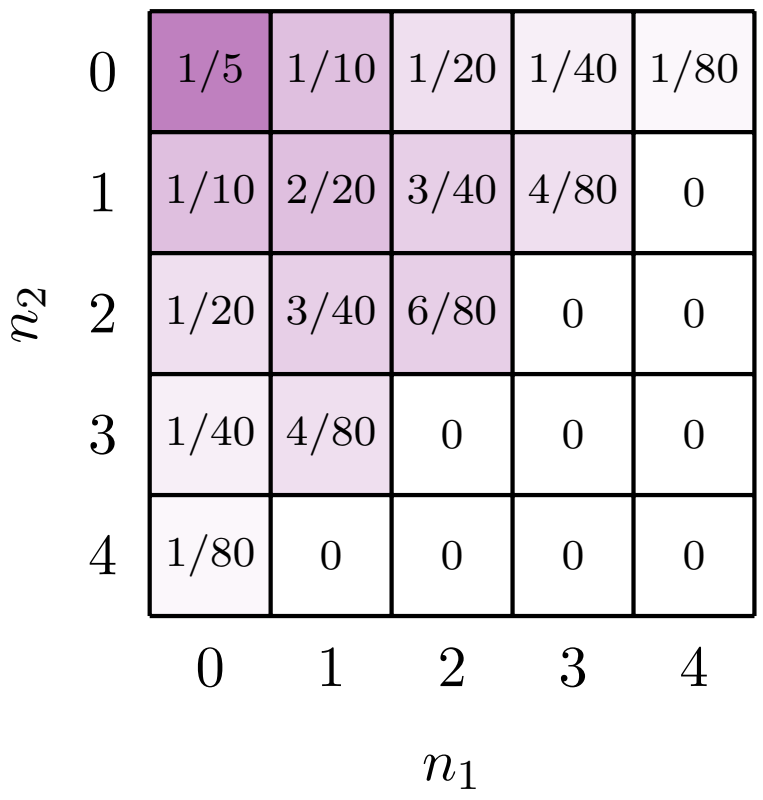

Figure~\ref{fig:probability-lattice} illustrates an example lattice for \(M=2\), \(N=4\). The lattice has a triangular form due to the constraint \(n_1+n_2\le N\).

\subsection{Coefficient operators}
\label{sec:coefficient-operators}

We first define operators that act directly on the measure functions \(\Psi_t^{(k)}(\mathbf n)\).

\begin{definition}[Coefficient ladder operators]
\label{def:coeff-ops}
For each species \(\omega\), define the coefficient raising and lowering operators
\[
    \hat p_\omega
    =
    (k+1)p_\omega(t),
    \qquad
    \hat x_\omega
    =
    \frac{1}{k}\frac{\partial}{\partial p_\omega(t)},
\]
where \(k=|\mathbf n|\) is evaluated on the sector of the function to which the operator is applied.
\end{definition}

\begin{proposition}[Coefficient action rules]
\label{prop:coeff-actions}
For every graded measure \(\Psi_t^{(k)}(\mathbf n)\),
\[
    \hat p_\omega \Psi_t^{(k)}(\mathbf n)
    =
    (n_\omega+1)\Psi_t^{(k+1)}(\mathbf n+\mathbf e_\omega),
\]
and
\[
    \hat x_\omega \Psi_t^{(k)}(\mathbf n)
    =
    \Psi_t^{(k-1)}(\mathbf n-\mathbf e_\omega),
\]
with the convention that \(\Psi_t^{(k)}(\mathbf n)=0\) if \(\mathbf n\notin\mathbb Z_{\ge0}^M\) or \(k>N\).
\end{proposition}

\begin{proof}
Direct differentiation of \eqref{eq:graded-measure} using the product structure.
\end{proof}

The number operator is
\begin{equation}
    \hat n_\omega
    =
    \hat p_\omega\hat x_\omega,
    \qquad
    \hat n_\omega\Psi_t^{(k)}(\mathbf n)
    =
    n_\omega\Psi_t^{(k)}(\mathbf n).
\end{equation}

\begin{proposition}[Coefficient commutation relations]
\label{prop:coeff-comm}
The coefficient operators satisfy
\[
    [\hat x_\alpha,\hat p_\beta]=\delta_{\alpha\beta},
    \qquad
    [\hat x_\alpha,\hat x_\beta]=[\hat p_\alpha,\hat p_\beta]=0.
\]
\end{proposition}

\begin{proof}
Direct computation using the actions of Definition~\ref{def:coeff-ops}.
\end{proof}

\begin{proposition}[Coefficient adjoints]
\label{prop:coeff-adjoints}
With respect to the flat inner product
\[
    \braket{\Phi|\Psi}
    =
    \sum_{\mathbf n\in\mathcal F_{\leq N}}
    \Phi(\mathbf n)\Psi(\mathbf n),
\]
the adjoints of \(\hat p_\omega\) and \(\hat x_\omega\) are
\[
    \hat p_\omega^\dagger\Phi(\mathbf n)
    =
    n_\omega\Phi(\mathbf n-\mathbf e_\omega),
    \qquad
    \hat x_\omega^\dagger\Phi(\mathbf n)
    =
    \Phi(\mathbf n+\mathbf e_\omega).
\]
\end{proposition}

\begin{proof}
See Appendix~\ref{app:coeff-adjoint}.
\end{proof}

\subsection{Basis operators}
\label{sec:basis-operators}

The basis operators act on the state vectors \(\ket{\boldsymbol\Psi(t)}\) and are the contravariant counterparts of the coefficient operators.

\begin{definition}[Basis ladder operators]
\label{def:basis-ops}
For each species \(\omega\), define
\[
    \hat a_\omega
    \ket{\mathbf e_{\mathbf n}^{(k)}}
    =
    \frac{n_\omega+1}{k+1}
    \ket{\mathbf e_{\mathbf n+\mathbf e_\omega}^{(k+1)}},
\]
and
\[
    \hat b_\omega
    \ket{\mathbf e_{\mathbf n}^{(k)}}
    =
    k
    \ket{\mathbf e_{\mathbf n-\mathbf e_\omega}^{(k-1)}}.
\]
\end{definition}

The number operator is
\[
    \hat n_\omega
    =
    \hat a_\omega\hat b_\omega,
    \qquad
    \hat n_\omega\ket{\mathbf e_{\mathbf n}^{(k)}}
    =
    n_\omega\ket{\mathbf e_{\mathbf n}^{(k)}}.
\]

\begin{proposition}[Basis commutation relations]
\label{prop:basis-comm}
The basis operators satisfy
\[
    [\hat b_\omega,\hat a_\beta]=\delta_{\omega\beta},
    \qquad
    [\hat a_\omega,\hat a_\beta]=[\hat b_\omega,\hat b_\beta]=0.
\]
\end{proposition}

\begin{proof}
Direct computation using the actions of Definition~\ref{def:basis-ops}.
\end{proof}

\begin{proposition}[Basis adjoints]
\label{prop:basis-adjoints}
With respect to the inner product of Proposition~\ref{prop:occ-inner-product}, the adjoints of \(\hat a_\omega\) and \(\hat b_\omega\) act on kets as
\[
    \hat a_\omega^\dagger
    \ket{\mathbf e_{\mathbf n}^{(k)}}
    =
    \ket{\mathbf e_{\mathbf n-\mathbf e_\omega}^{(k-1)}},
\]
and
\[
    \hat b_\omega^\dagger
    \ket{\mathbf e_{\mathbf n}^{(k)}}
    =
    (n_\omega+1)
    \ket{\mathbf e_{\mathbf n+\mathbf e_\omega}^{(k+1)}}.
\]
\end{proposition}

\begin{proof}
See Appendix~\ref{app:coeff-adjoint} for the analogous coefficient computation; the basis computation follows the same pattern.
\end{proof}

\begin{proposition}[Contravariance]
\label{prop:contravariance}
For every state \(\ket{\boldsymbol\Psi(t)}\), the matrix elements satisfy
\[
    \braket{\mathbf e_{\mathbf n}^{(k)}|\hat a_\omega|\boldsymbol\Psi(t)}
    =
    \hat x_\omega \braket{\mathbf e_{\mathbf n}^{(k)}|\boldsymbol\Psi(t)},
\]
and
\[
    \braket{\mathbf e_{\mathbf n}^{(k)}|\hat b_\omega|\boldsymbol\Psi(t)}
    =
    \hat p_\omega \braket{\mathbf e_{\mathbf n}^{(k)}|\boldsymbol\Psi(t)}.
\]
\end{proposition}

\begin{proof}
Follows from the action rules and \eqref{eq:graded-measure}.
\end{proof}

\subsection{Generalised number operators and normal ordering}
\label{sec:generalised-ops}

\begin{definition}[Generalised number operators]
\label{def:generalised-ops}
For each integer \(C\ge0\), define
\[
    \hat N_\omega^{(C)}
    =
    [\hat p_\omega]^C[\hat x_\omega]^C,
    \qquad
    \hat M_\omega^{(C)}
    =
    [\hat a_\omega]^C[\hat b_\omega]^C.
\]
\end{definition}

\begin{proposition}[Falling-factorial action]
\label{prop:fractorial-action}
For \(C\ge0\),
\[
    \hat N_\omega^{(C)}\Psi_t^{(k)}(\mathbf n)
    =
    \frac{n_\omega!}{(n_\omega-C)!}\,\Psi_t^{(k)}(\mathbf n),
\]
and
\[
    \hat M_\omega^{(C)}\ket{\mathbf e_{\mathbf n}^{(k)}}
    =
    \frac{n_\omega!}{(n_\omega-C)!}\,\ket{\mathbf e_{\mathbf n}^{(k)}}.
\]
\end{proposition}

\begin{proof}
Induction from the repeated application rules: for coefficient operators,
\[
    [\hat p_\omega]^C\Psi_t^{(k)}(\mathbf n)
    =
    \frac{(n_\omega+C)!}{n_\omega!}\Psi_t^{(k+C)}(\mathbf n+C\mathbf e_\omega),
\]
and
\[
    [\hat x_\omega]^C\Psi_t^{(k)}(\mathbf n)
    =
    \Psi_t^{(k-C)}(\mathbf n-C\mathbf e_\omega).
\]
Applying first the lowering and then the raising operator gives the stated falling factorial. The basis case is analogous.
\end{proof}

Note that in both definitions the lowering operators stand to the right of the raising operators; this is \emph{normal ordering}.

\subsection{Coherent states}
\label{sec:coherent-states}

The vacuum bra \(\bra{\mathbf e_{\mathbf 0}^{(0)}}\) satisfies
\[
    \bra{\mathbf e_{\mathbf n}^{(k)}}
    =
    \bra{\mathbf e_{\mathbf 0}^{(0)}}
    \prod_{\omega=1}^{M}
    \frac{[\hat b_\omega]^{n_\omega}}{n_\omega!}.
\]

\begin{definition}[Coherent bra]
\label{def:coherent-bra}
Define the infinite coherent bra
\[
    \bra{\mathbf 1_\infty}
    =
    \bra{\mathbf e_{\mathbf 0}^{(0)}}
    \exp\!\left(
        \sum_{\omega=1}^{M}\hat b_\omega
    \right).
\]
\end{definition}

\begin{proposition}[Coherent-state property]
\label{prop:coherent-property}
For every species \(\omega\),
\[
    \bra{\mathbf 1_\infty}\hat a_\omega
    =
    \bra{\mathbf 1_\infty}.
\]
Furthermore, on physical states \(\ket{\boldsymbol\Psi(t)}\) supported in \(\mathcal F_{\leq N}\),
\[
    \braket{\mathbf 1_\infty|\boldsymbol\Psi(t)}
    =
    \braket{\mathbf 1_{|\mathcal F_{\leq N}|}|\boldsymbol\Psi(t)}
    =
    1.
\]
\end{proposition}

\begin{proof}
The first identity follows from the commutation relations and the vacuum annihilation property. The second follows because the components of \(\bra{\mathbf 1_\infty}\) with \(k>N\) annihilate \(\ket{\boldsymbol\Psi(t)}\).
\end{proof}

\subsection{Observables and expectation values}
\label{sec:observables}

An observable is a real function \(\mathcal O:\mathcal F_{\leq N}\to\mathbb R\). Polynomials in the falling factorials \(n_\omega!/(n_\omega-C)!\) have a unique operator representation via the substitution
\[
    \frac{n_\omega!}{(n_\omega-C)!}
    \mapsto
    \hat M_\omega^{(C)}.
\]

\begin{proposition}[Expectation value formula]
\label{prop:expectation}
For any observable \(\mathcal O\) with operator representative \(\hat{\mathcal O}\),
\[
    \langle\mathcal O\rangle
    =
    \sum_{\mathbf n\in\mathcal F_{\leq N}}
    \mathcal O(\mathbf n)\Psi_t(\mathbf n)
    =
    \braket{\mathbf 1_\infty|\hat{\mathcal O}|\boldsymbol\Psi(t)}.
\]
\end{proposition}

\begin{proof}
The equality follows from the diagonal action of \(\hat{\mathcal O}\) on occupation-number kets and the coherent-state property.
\end{proof}

\begin{example}
For the number operator \(\hat n_\omega=\hat a_\omega\hat b_\omega\), Proposition~\ref{prop:coherent-property} gives
\[
    \langle n_\omega\rangle
    =
    \braket{\mathbf 1_\infty|\hat a_\omega\hat b_\omega|\boldsymbol\Psi(t)}
    =
    \braket{\mathbf 1_\infty|\hat b_\omega|\boldsymbol\Psi(t)}.
\]
Similarly,
\[
    \langle n_\omega(n_\omega-1)\rangle
    =
    \braket{\mathbf 1_\infty|\hat b_\omega^2|\boldsymbol\Psi(t)}.
\]
\end{example}

This completes the formal construction of the Fock-lattice operator algebra. The next section uses these results to formulate chemical reaction networks and to derive their stochastic and macroscopic dynamics.

\section{Chemical reaction networks: stochastic and macroscopic dynamics}
\label{sec:crn}

This section uses the Fock-lattice operator algebra of Section~\ref{sec:operator-algebra} to formulate chemical reaction networks (CRNs) and to derive their stochastic and macroscopic dynamics. The combinatorial propensity, the chemical master equation, the graph-generator structure, Gillespie's stochastic simulation algorithm, the finite-state projection, the Heisenberg equations of motion, the law of mass action, and the macroscopic rate equations all follow from the same coefficient generator. A chemical-reaction-network analogue of the friendship paradox then emerges from the graph structure of this generator.

Throughout, \(M\ge1\) is the number of species and \(N\ge0\) the maximum total particle number imposed by the finite Fock lattice \(\mathcal F_{\leq N}\). The state space is always a subset of \(\mathcal F_{\leq N}\), unless the thermodynamic limit is explicitly taken.

\subsection{Complexes, reactions, and propensities}
\label{sec:crn-defs}

\begin{definition}[Chemical reaction network] \cite{feinberg2019}
\label{def:crn}
A chemical reaction network (CRN) is a triple \((\mathcal S,\mathcal Q,\mathcal R)\), where
\begin{itemize}
    \item \(\mathcal S=\{S_1,\dots,S_M\}\) is the set of species;
    \item \(\mathcal Q=\{q_0,\dots,q_{Q-1}\}\) is a finite set of complexes, each represented by a linear combination of species
    \[
        q_i
        =
        \sum_{\omega=1}^{M}
        Q_{\omega,i} S_{\omega}.
    \]
    with non-negative coefficients $Q_{\omega,i}$, and with \(q_0 = 0\) the empty complex; the degree of a complex \(q_i\) is
    \[
        \kappa_i=\sum_{\omega=1}^{M}Q_{\omega,i}.
    \]
    Complexes are identified with vectors in the Fock space. For a network whose complexes have degree at most \(p\), the set \(\mathcal Q\) is in bijection with \(\mathcal F_{\leq p}\). In particular, when \(p=N\), there is an isomorphism of finite sets
    \[
        \mathcal Q \simeq \mathcal F_{\leq N}
    \]
    via
    \[
        q_i \in \mathcal{Q} \mapsto \mathbf{q}_i = (Q_{1,i},\dots,Q_{M,i}) \in \mathcal{F}_{\leq N}.
    \]
    
    This identification is fundamental to the operator construction of CRN dynamics.

    \item \(\mathcal R = \{(i,j):q_i,q_j\in\mathcal Q,\ i\ne j\}\) is the set of directed reactions, each written as
    \[
        q_i\xrightarrow{\,z_{ij}\,} q_j,
    \]
    where \(z_{ij}>0\) is the microscopic rate constant interpreted as \emph{rate at which a unit of complex \(q_i\) transforms into a unit of complex \(q_j\)}.
\end{itemize}
The stoichiometric change of reaction \((i,j)\) is
\[
    \Delta\mathbf q_{ij}
    =
    \mathbf q_j-\mathbf q_i
    =
    \left(Q_{1,j}-Q_{1,i},\dots,Q_{M,j}-Q_{M,i}\right).
\]
\end{definition}

For \(\mathbf n=(n_1,\dots,n_M)\in\mathcal F_{\leq N}\) with \(k=|\mathbf n|\), define the combinatorial factor
\begin{equation}
    h_i(\mathbf n)
    =
    \prod_{\omega=1}^{M}
    \binom{n_\omega}{Q_{\omega,i}},
    \qquad
    \binom{n}{k}=0\ \ \text{if } k>n,
    \label{eq:comb-factor}
\end{equation}
which counts the number of units of complex \(q_i\) that can be formed in the system given that it is at occupation number state \(\mathbf{n}\). Then,
\begin{equation}
    \label{eq:fund-hyp}
    r_{i\to j}(\mathbf n) \ dt
    =
    z_{ij}\,h_i(\mathbf n) \ dt
\end{equation}
is the probability that the system performs reaction \(q_i\to q_j\) in the infinitesimal interval \([t,t+dt]\). Equation~\eqref{eq:fund-hyp} is known as the fundamental hypothesis of the stochastic formulation of chemical kinetics \cite{gillespie1977exact}. The central result of this subsection is that this is not an independent hypothesis but a theorem that follows from the theory of Section~\ref{sec:coefficient-operators}.

Recall the complex coefficient operators:
\[
    \hat P_i
    =
    \prod_{\omega=1}^{M}[\hat p_\omega]^{Q_{\omega,i}},
    \qquad
    \hat X_i
    =
    \prod_{\omega=1}^{M}[\hat x_\omega]^{Q_{\omega,i}}.
\]

\begin{theorem}[Combinatorial propensity]
\label{thm:combinatorial-propensity}
For every \(\mathbf n\in\mathcal F_{\leq N}\) with \(k=|\mathbf n|\),
\begin{equation}
    \frac{\hat P_i\hat X_i}{\prod_{\omega=1}^{M}Q_{\omega,i}!}
    \Psi_t^{(k)}(\mathbf n)
    =
    h_i(\mathbf n)
    \Psi_t^{(k)}(\mathbf n),
    \label{eq:diagonal-propensity}
\end{equation}
and for every reaction \((i,j)\),
\begin{equation}
    \frac{\hat P_i\hat X_j}{\prod_{\omega=1}^{M}Q_{\omega,i}!}
    \Psi_t^{(k)}(\mathbf n)
    =
    h_i(\mathbf n-\Delta\mathbf q_{ij})
    \Psi_t^{(k-\Delta\kappa_{ij})}(\mathbf n-\Delta\mathbf q_{ij}),
    \label{eq:offdiagonal-propensity}
\end{equation}
where \(\Delta\kappa_{ij}=\kappa_j-\kappa_i\), with the convention that \(\Psi_t^{(r)}(\mathbf m)=0\) if \(\mathbf m\notin\mathbb Z_{\ge0}^M\) or \(r>N\).
\end{theorem}

\begin{proof}
Direct application of
\[
    \hat P_i\hat X_i \qquad \text{and} \qquad \hat P_i\hat X_j
\]
to \(\Psi_t^{(k)}(\mathbf n)\). See Appendix~\ref{app:reaction-matrix} for the detailed computation.
\end{proof}

By Theorem~\ref{thm:combinatorial-propensity}, the coefficient
\[
    r_{i\to j}(\mathbf n)
    =
    z_{ij}\,h_i(\mathbf n)
\]
is exactly the eigenvalue of the diagonal loss operator \(z_{ij}\hat P_i\hat X_i/\prod Q_{\omega,i}!\). Therefore the classical fundamental hypothesis is a derived statement about the normal-ordered coefficient operators.

\subsection{The chemical master equation}
\label{sec:cme}

\begin{definition}[Coefficient reaction operator]
\label{def:coeff-reaction-op}
For a reaction \(q_i\to q_j\), define
\[
    \hat G_{i\to j}
    =
    \frac{z_{ij}}{\prod_{\omega=1}^{M}Q_{\omega,i}!}
    \hat P_i
    \left(\hat X_j-\hat X_i\right).
\]
For a full network, define
\[
    \hat G
    =
    \sum_{(i,j)\in\mathcal R}\hat G_{i\to j}.
\]
The adjoint of \(\hat G_{i\to j}\) with respect to the flat inner product is
\[
    \hat G_{i\to j}^\dagger
    =
    \frac{z_{ij}}{\prod_{\omega=1}^{M}Q_{\omega,i}!}
    \left(\hat X_j^\dagger-\hat X_i^\dagger\right)
    \hat P_i^\dagger.
\]
\end{definition}

\begin{theorem}[Chemical master equation]
\label{thm:cme}
The coefficient \(\Psi_t^{(k)}(\mathbf n)\) evolves according to
\[
    \frac{d}{dt}\Psi_t^{(k)}(\mathbf n)
    =
    \hat G\Psi_t^{(k)}(\mathbf n).
\]
Equivalently,
\[
    \frac{d}{dt}\Psi_t^{(k)}(\mathbf n)
    =
    \sum_{(i,j)\in\mathcal R}
    \left[
        r_{i\to j}(\mathbf n-\Delta\mathbf q_{ij})
        \Psi_t^{(k-\Delta\kappa_{ij})}(\mathbf n-\Delta\mathbf q_{ij})
        -
        r_{i\to j}(\mathbf n)
        \Psi_t^{(k)}(\mathbf n)
    \right].
    \label{eq:cme-coeff}
\]
\end{theorem}

\begin{proof}
Apply \(\hat G_{i\to j}\) to \(\Psi_t^{(k)}(\mathbf n)\). The first term uses \eqref{eq:offdiagonal-propensity}; the second uses \eqref{eq:diagonal-propensity}. Summing over \((i,j)\in\mathcal R\) gives the stated equation.
\end{proof}

\subsection{Generator matrix on the Fock lattice}
\label{sec:generator-matrix}

Collect the coefficients into a vector
\[
    \boldsymbol\Psi(t)
    =
    \left(\Psi_t^{(k(\mathbf n))}(\mathbf n)\right)_{\mathbf n\in\mathcal F_{\leq N}}.
\]
On the infinite lattice \(\mathcal F_\infty=\mathbb Z_{\ge0}^M\), the forward Kolmogorov generator \(\mathbf G^\infty\) has entries
\begin{equation}
    G^\infty_{\mathbf m,\mathbf n}
    =
    \begin{cases}
        r_{\mathbf n\to\mathbf m}, & \mathbf m\ne\mathbf n,\\[6pt]
        -\sum_{\mathbf m'\ne\mathbf n}r_{\mathbf n\to\mathbf m'}, & \mathbf m=\mathbf n.
    \end{cases}
    \label{eq:gen-infinite}
\end{equation}
Row indices denote targets; column indices denote sources.

On the finite lattice \(\mathcal F_{\leq N}\), we impose the following FSP absorbing-boundary convention: \(\mathbf G\) is the restriction of \(\mathbf G^\infty\) to rows and columns indexed by \(\mathcal F_{\leq N}\), but with off-diagonal entries leading outside \(\mathcal F_{\leq N}\) omitted. The diagonal loss terms are retained, so probability may leak through the truncation boundary.

\begin{proposition}[Column-sum property on the infinite lattice]
\label{prop:colsum}
On \(\mathcal F_\infty\),
\[
    \mathbf 1^{\mathrm T}\mathbf G^\infty
    =
    \mathbf 0,
\]
where \(\mathbf 1\) is the all-ones vector. Hence \(\mathbf G^\infty\) is a Markov generator.
\end{proposition}

\begin{proof}
For fixed column \(\mathbf n\), the sum over rows \(\mathbf m\) of \(G^\infty_{\mathbf m,\mathbf n}\) is the total outgoing rate minus the diagonal loss, which is zero by definition.
\end{proof}

\begin{remark}[Boundary conditions]
\label{rem:boundary}
The finite lattice alone does not specify boundary behaviour. In this paper, transitions leaving \(\mathcal F_{\leq N}\) are discarded while their loss terms remain; this is an FSP absorbing boundary. For reactions preserving total particle number, the restriction to a fixed sector \(\mathcal F_k\) is automatically closed. A reflecting boundary would require mapping outgoing transitions back into \(\mathcal F_{\leq N}\), restoring zero column sums on the finite set.
\end{remark}

The finite-lattice CME is therefore
\begin{equation}
    \frac{d}{dt}\boldsymbol\Psi(t)
    =
    \mathbf G\boldsymbol\Psi(t).
    \label{eq:cme-vector}
\end{equation}

\subsection{Graph structure of the generator}
\label{sec:graph-structure}

Let
\[
    \mathbf A
    =
    \mathbf G-\operatorname{diag}(\mathbf G)
\]
be the adjacency matrix of the reaction graph on \(\mathcal F_{\leq N}\), so that
\[
    \mathbf A_{\mathbf m,\mathbf n}
    =
    r_{\mathbf n\to\mathbf m}
    \qquad (\mathbf m\ne\mathbf n),
\]
and \(\mathbf A_{\mathbf n,\mathbf n}=0\).

Define the incoming flux
\[
    f_{\mathrm{in}}(\mathbf n)
    =
    \sum_{\substack{\mathbf m\ne\mathbf n\\\mathbf m\in\mathcal F_{\leq N}}}
    r_{\mathbf m\to\mathbf n}
    =
    (\mathbf A\mathbf 1)(\mathbf n),
\]
and the outgoing flux
\[
    f_{\mathrm{out}}(\mathbf n)
    =
    \sum_{\substack{\mathbf m\ne\mathbf n\\\mathbf m\in\mathcal F_{\leq N}}}
    r_{\mathbf n\to\mathbf m}
    =
    (\mathbf A^{\mathrm T}\mathbf 1)(\mathbf n).
\]

\begin{proposition}[Generator as graph Laplacian]
\label{prop:graph-laplacian}
The generator has the form
\[
    \mathbf G
    =
    \mathbf A-\mathbf D,
\]
with \(\mathbf D=\operatorname{diag}(f_{\mathrm{out}})\). On the infinite lattice, \(\mathbf D_{\mathbf n,\mathbf n}=f_{\mathrm{out}}(\mathbf n)\), and \(\mathbf G^\infty\) is a graph Laplacian.
\end{proposition}

\begin{proof}
Immediate from the definitions.
\end{proof}

\subsection{Stochastic simulation algorithm}
\label{sec:ssa}

\begin{theorem}[SSA as stochastic unravelling]
\label{thm:ssa}
The stochastic simulation algorithm (SSA) of Gillespie \cite{gillespie1977exact,gillespie2007stochastic} is a stochastic unravelling of the operator splitting
\[
    \exp[\mathbf G^\infty t]
    =
    \exp[(\mathbf A-\mathbf D)t],
\]
where \(\mathbf A\) contains the off-diagonal propensities and \(\mathbf D=\operatorname{diag}(f_{\mathrm{out}})\) contains the total outgoing rates.
\end{theorem}

\begin{proof}
Writing the generator as \(\mathbf G^\infty=\mathbf A-\mathbf D\), the exact propagator is \(\exp[(\mathbf A-\mathbf D)t]\). For small \(t\),
\[
    \exp[\mathbf G^\infty t]
    \approx
    \exp[\mathbf A t]\exp[-\mathbf D t].
\]
The factor \(\exp[-\mathbf D t]\) acts diagonally:
\[
    \left(\exp[-\mathbf D t]\Psi\right)(\mathbf n)
    =
    \exp\left[-f_{\mathrm{out}}(\mathbf n)t\right]\Psi(\mathbf n),
\]
which is the survival probability that no reaction occurs before time \(t\). The off-diagonal operator \(\mathbf A\) enacts the discrete jumps with probabilities proportional to \(r_{\mathbf n\to\mathbf m}\). Thus SSA sampling corresponds to a stochastic unravelling of this split propagator.
\end{proof}

\subsection{Finite-state projection}
\label{sec:fsp}

\begin{proposition}[FSP generator]
\label{prop:fsp}
The finite-state projection (FSP) generator on \(\mathcal F_{\leq N}\) is the truncated generator \(\mathbf G\) of \eqref{eq:gen-infinite}, with the boundary convention of Remark~\ref{rem:boundary}. The FSP solution is
\[
    \boldsymbol\Psi(T)
    =
    \exp[\mathbf G T]\boldsymbol\Psi(0).
\]
\end{proposition}

\begin{proof}
This is the definition of the finite-lattice CME~\eqref{eq:cme-vector}; its formal solution is the matrix exponential.
\end{proof}

\subsection{Fock-lattice cellular automata}
\label{sec:flca}

Let \(\mathbf{G}\) be the finite-lattice generator constructed in Section~\ref{sec:generator-matrix}.

A cellular automaton on a finite configuration set \(\mathcal X\) is a deterministic discrete-time map
\[
    \Phi:\mathbb R^{|\mathcal X|}\to\mathbb R^{|\mathcal X|},
\]
such that the update at each site \(x\in\mathcal X\) depends only on the state at \(x\) and on a fixed finite set of neighbours of \(x\) in the underlying graph \cite{wolfram1984}.

The FLCA is the cellular automaton obtained by applying this principle to the reaction graph on \(\mathcal F_{\leq N}\).

\begin{definition}[FLCA update operator]
\label{def:flca-update}
For a fixed time step \(\Delta t>0\), define the one-step FLCA update operator
\[
    U_1
    =
    \mathbf I+\mathbf G\Delta t.
\]
The FLCA is the discrete-time linear dynamical system
\[
    \boldsymbol\Psi_{k+1}
    =
    U_1\boldsymbol\Psi_k,
    \qquad
    \boldsymbol\Psi_0
    =
    \boldsymbol\Psi(0).
\]
\end{definition}

\begin{proposition}[Local stochastic update]
\label{prop:flca-local}
For every state \(\mathbf n\in\mathcal F_{\leq N}\),
\[
    (U_1\boldsymbol\Psi)(\mathbf n)
    =
    \left(
        1-f_{\mathrm{out}}(\mathbf n)\Delta t
    \right)
    \Psi(\mathbf n)
    +
    \Delta t
    \sum_{\substack{\mathbf m\in\mathcal F_{\leq N}\\[2pt]
    \mathbf m\ne\mathbf n}}
    r_{\mathbf m\to\mathbf n}
    \Psi(\mathbf m),
\]
where \(f_{\mathrm{out}}(\mathbf n)\) and \(r_{\mathbf m\to\mathbf n}\) are the outgoing flux and transition propensities defined in Section~\ref{sec:graph-structure}.

Thus the update at \(\mathbf n\) depends only on \(\Psi(\mathbf n)\) and on the reaction-graph neighbours that can reach \(\mathbf n\) in one transition.
\end{proposition}

\begin{proof}
By Proposition~\ref{prop:graph-laplacian},
\[
    \mathbf G
    =
    \mathbf A-\mathbf D,
    \qquad
    \mathbf D
    =
    \operatorname{diag}(f_{\mathrm{out}}).
\]
Therefore
\[
    U_1
    =
    \mathbf I
    +
    \Delta t\,\mathbf A
    -
    \Delta t\,\mathbf D.
\]
Evaluating the state at \(\mathbf n\), the diagonal part contributes
\[
    \left(
        1-f_{\mathrm{out}}(\mathbf n)\Delta t
    \right)
    \Psi(\mathbf n),
\]
while the off-diagonal part contributes the weighted sum of incoming propensities from all sources \(\mathbf m\) with \(\mathbf A_{\mathbf n,\mathbf m}>0\), that is, \(r_{\mathbf m\to\mathbf n}\).

This proves the claimed local update formula.
\end{proof}

\begin{proposition}[Non-negativity of one-step updates]
\label{prop:flca-nonneg}
Let
\[
    \lambda_{\max}
    =
    \max_{\mathbf n\in\mathcal F_{\leq N}}
    f_{\mathrm{out}}(\mathbf n),
\]
with the convention \(\lambda_{\max}=0\) if all outgoing fluxes vanish.

Assume
\[
    0
    <
    \Delta t
    \le
    \frac{1}{\lambda_{\max}},
\]
or \(\Delta t>0\) arbitrary if \(\lambda_{\max}=0\).

If \(\boldsymbol\Psi\ge0\) entrywise, then \(U_1\boldsymbol\Psi\ge0\) entrywise.
\end{proposition}

\begin{proof}
The off-diagonal coefficients \(\Delta t\,r_{\mathbf m\to\mathbf n}\) are non-negative.

It remains to check the diagonal coefficient
\[
    1-f_{\mathrm{out}}(\mathbf n)\Delta t.
\]
By the definition of \(\lambda_{\max}\),
\[
    f_{\mathrm{out}}(\mathbf n)
    \le
    \lambda_{\max},
\]
and hence
\[
    f_{\mathrm{out}}(\mathbf n)\Delta t
    \le
    \lambda_{\max}\Delta t
    \le
    1.
\]
Therefore every diagonal coefficient is non-negative.

Since all coefficients in the update are non-negative, the updated vector is non-negative whenever the input vector is non-negative.
\end{proof}

\begin{remark}[Mass monotonicity]
\label{rem:flca-mass}
On the infinite lattice \(\mathcal F_\infty\), the column-sum-zero property \(\mathbf 1^{\mathrm T}\mathbf G^\infty=\mathbf 0\) implies
\[
    \mathbf 1^{\mathrm T}(U_1\boldsymbol\Psi)
    =
    \mathbf 1^{\mathrm T}\boldsymbol\Psi.
\]
On the finite truncated lattice \(\mathcal F_{\leq N}\), probability may leave through the FSP absorbing boundary, so in general the total mass does not increase:
\[
    \mathbf 1^{\mathrm T}(U_1\boldsymbol\Psi)
    \le
    \mathbf 1^{\mathrm T}\boldsymbol\Psi,
\]
with equality whenever no transition from the support of \(\boldsymbol\Psi\) leaves \(\mathcal F_{\leq N}\).
\end{remark}

\begin{proposition}[First-order consistency]
\label{prop:flca-consistency}
Let \(\boldsymbol\Psi(t)\) solve the finite-lattice CME
\[
    \frac{d}{dt}\boldsymbol\Psi(t)
    =
    \mathbf G\boldsymbol\Psi(t).
\]
Then for every fixed \(t\),
\[
    U_1\boldsymbol\Psi(t)
    =
    \boldsymbol\Psi(t+\Delta t)
    +
    O(\Delta t^2),
\]
where the \(O(\Delta t^2)\) term is uniform over finite time intervals because \(\mathbf G\) is a fixed finite-dimensional matrix.
\end{proposition}

\begin{proof}
Taylor expansion gives
\[
    \boldsymbol\Psi(t+\Delta t)
    =
    \boldsymbol\Psi(t)
    +
    \Delta t\frac{d}{dt}\boldsymbol\Psi(t)
    +
    O(\Delta t^2).
\]
Using the CME,
\[
    \boldsymbol\Psi(t+\Delta t)
    =
    \boldsymbol\Psi(t)
    +
    \Delta t\,\mathbf G\boldsymbol\Psi(t)
    +
    O(\Delta t^2)
    =
    U_1\boldsymbol\Psi(t)
    +
    O(\Delta t^2).
\]
This is precisely the stated local consistency estimate.
\end{proof}

\begin{remark}[Krylov subspace structure]
\label{rem:flca-krylov}
After \(k\) steps, the FLCA state is
\[
    \boldsymbol\Psi_k
    =
    U_1^k\boldsymbol\Psi_0.
\]
Since \(U_1=\mathbf I+\Delta t\,\mathbf G\), binomial expansion gives
\[
    U_1^k
    =
    \sum_{\ell=0}^{k}
    \binom{k}{\ell}
    (\Delta t)^{\ell}
    \mathbf G^{\ell}.
\]
Therefore
\[
    \boldsymbol\Psi_k
    \in
    \operatorname{span}
    \left\{
        \boldsymbol\Psi_0,
        \mathbf G\boldsymbol\Psi_0,
        \dots,
        \mathbf G^k\boldsymbol\Psi_0
    \right\},
\]
the \((k+1)\)-dimensional Krylov subspace generated by \(\mathbf G\) from \(\boldsymbol\Psi_0\).

This observation connects the FLCA iteration to standard Krylov subspace methods and underlies the possibility of hybrid FLCA-FSP schemes, in which the same iterates used for local probability transport also serve as a basis for spectral approximation of \(\mathbf G\).
\end{remark}

\subsection{Observables and Heisenberg equations}
\label{sec:observables-eqs}

An observable \(\mathcal O:\mathcal F_{\leq N}\to\mathbb R\) has expectation
\[
    \langle\mathcal O\rangle_t
    =
    \sum_{\mathbf n\in\mathcal F_{\leq N}}
    \mathcal O(\mathbf n)\Psi_t^{(k(\mathbf n))}(\mathbf n).
\]
Let \(\mathbf o\) be the column vector of values \(\mathcal O(\mathbf n)\). Then
\[
    \langle\mathcal O\rangle_t
    =
    \mathbf o^{\mathrm T}\boldsymbol\Psi(t).
\]

\begin{proposition}[Adjoint and Heisenberg equations]
\label{prop:heisenberg}
The expectation evolves according to
\[
    \frac{d}{dt}\langle\mathcal O\rangle_t
    =
    \mathbf o^{\mathrm T}\mathbf G\boldsymbol\Psi(t)
    =
    (\mathbf G^{\mathrm T}\mathbf o)^{\mathrm T}\boldsymbol\Psi(t).
\]
Equivalently, observables evolve under the adjoint generator \(\mathbf G^{\mathrm T}\).
\end{proposition}

\begin{proof}
Differentiate \(\mathbf o^{\mathrm T}\boldsymbol\Psi(t)\) and use \eqref{eq:cme-vector}.
\end{proof}

For the particular observable \(n_\alpha\), the number operator expectation satisfies
\begin{equation}
    \frac{d}{dt}\langle n_\alpha\rangle
    =
    \sum_{(i,j)\in\mathcal R}
    \left(Q_{\alpha,j}-Q_{\alpha,i}\right)
    \langle r_{i\to j}(\mathbf n)\rangle.
    \label{eq:first-moment}
\end{equation}
This is the mesoscopic balance equation; it is not closed because \(\langle r_{i\to j}(\mathbf n)\rangle\) involves higher moments.

\subsection{Law of mass action and macroscopic rate equations}
\label{sec:mass-action}

The law of mass action \cite{horn1972} states that the rate of a reaction \(q_i \rightarrow q_j\) is proportional, up to a non-negative constant, to the product of concentrations \(y_\omega\) of the reactants, with each raised to a power matching its stoichiometric coefficient in the reactant complex, i.e.,
\[
    r_{i \rightarrow j}(\mathbf{y})\propto \prod_{\omega=1}^{M}
    y_\omega^{Q_{\omega,i}}.
\]

The objective of this subsection is to show that the law of mass action can also be written as a theorem under our formalism; it follows by scaling the mesoscopic propensity. A rigorous treatment of the thermodynamic limit for Markov processes can be found in \cite{kurtz1970,kurtz1972,ethier2009}.

\begin{theorem}[Macroscopic law of mass action]
\label{thm:mass-action}
Let
\[
    z_{ij}
    =
    \rho_{ij}
    \left(
        \prod_{\omega=1}^{M}
        Q_{\omega,i}!
    \right)
    N^{1-\kappa_i},
\]
where \(\kappa_i=\sum_{\omega=1}^{M}Q_{\omega,i}\) and \(\rho_{ij}\ge0\) is fixed as \(N\to\infty\).
Define the concentrations
\[
    y_{\omega}
    =
    \frac{n_{\omega}}{N}.
\]
Then
\[
    \lim_{N\to\infty}
    \frac{1}{N}
    r_{i\to j}(N\mathbf y)
    =
    \rho_{ij}
    \prod_{\omega=1}^{M}
    y_{\omega}^{Q_{\omega,i}}.
\]
\end{theorem}

\begin{proof}
From Theorem~\ref{thm:combinatorial-propensity}, the propensity is
\[
    r_{i\to j}(N\mathbf y)
    =
    z_{ij}
    \prod_{\omega=1}^{M}
    \binom{N y_{\omega}}{Q_{\omega,i}}.
\]
Factorising the binomial coefficient as
\[
    \binom{N y_{\omega}}{Q_{\omega,i}}
    =
    \frac{
        (N y_{\omega})^{Q_{\omega,i}}
    }{
        Q_{\omega,i}!
    }
    \prod_{\ell=1}^{Q_{\omega,i}-1}
    \left(
        1-\frac{\ell}{N y_{\omega}}
    \right),
\]
we obtain
\[
    \frac{1}{N}
    r_{i\to j}(N\mathbf y)
    =
    \frac{z_{ij}}{N}
    \prod_{\omega=1}^{M}
    \left[
        \frac{
            (N y_{\omega})^{Q_{\omega,i}}
        }{
            Q_{\omega,i}!
        }
        \prod_{\ell=1}^{Q_{\omega,i}-1}
        \left(
            1-\frac{\ell}{N y_{\omega}}
        \right)
    \right].
\]
Substituting the assumed scaling
\[
    z_{ij}
    =
    \rho_{ij}
    \left(
        \prod_{\omega=1}^{M}
        Q_{\omega,i}!
    \right)
    N^{1-\kappa_i},
\]
and using
\[
    \prod_{\omega=1}^{M}
    N^{Q_{\omega,i}}
    =
    N^{\kappa_i},
\]
we get
\[
    \frac{1}{N}
    r_{i\to j}(N\mathbf y)
    =
    \rho_{ij}
    \left(
        \prod_{\omega=1}^{M}
        y_{\omega}^{Q_{\omega,i}}
    \right)
    \prod_{\omega=1}^{M}
    \prod_{\ell=1}^{Q_{\omega,i}-1}
    \left(
        1-\frac{\ell}{N y_{\omega}}
    \right).
\]
As \(N\to\infty\), the correction product tends to \(1\) for each fixed
\(\mathbf y\) with \(y_{\omega}>0\), while the expression vanishes
identically when \(y_{\omega}=0\) for some \(\omega\) with
\(Q_{\omega,i}>0\). Therefore
\[
    \lim_{N\to\infty}
    \frac{1}{N}
    r_{i\to j}(N\mathbf y)
    =
    \rho_{ij}
    \prod_{\omega=1}^{M}
    y_{\omega}^{Q_{\omega,i}}.
\]
\end{proof}

\begin{theorem}[Macroscopic rate equations]
\label{thm:rate-equations}
Assume \(\langle n_\alpha\rangle/N\to y_\alpha\) and \(\langle r_{i\to j}(\mathbf n)\rangle/N\to \bar r_{i\to j}(\mathbf y)\) as \(N\to\infty\). Then the concentrations satisfy
\[
    \frac{d y_\alpha}{dt}
    =
    \sum_{(i,j)\in\mathcal R}
    \left(Q_{\alpha,j}-Q_{\alpha,i}\right)
    \rho_{ij}
    \prod_{\omega=1}^{M}
    y_\omega^{Q_{\omega,i}}.
    \label{eq:macro-odes}
\]
\end{theorem}

\begin{proof}
Divide \eqref{eq:first-moment} by \(N\), take \(N\to\infty\), and apply Theorem~\ref{thm:mass-action}.
\end{proof}

Equation \eqref{eq:macro-odes} is the classical deterministic rate equation of chemical kinetics.

\subsection{The friendship paradox on the Fock lattice}
\label{sec:friendship}

The graph structure of \(\mathbf G\) gives rise to a CRN analogue of the friendship paradox \cite{feld1991,lerman2016}: states sampled according to how often they participate in reactions have higher average flux than states sampled uniformly.

Remembering the definitions of incoming and outgoing flux, the total flux can be computed as
\[
    f_{\mathrm{tot}}
    =
    \mathbf 1^{\mathrm T}\mathbf A\mathbf 1
    =
    \sum_{\mathbf n\in\mathcal F_{\leq N}}
    f_{\mathrm{in}}(\mathbf n)
    =
    \sum_{\mathbf n\in\mathcal F_{\leq N}}
    f_{\mathrm{out}}(\mathbf n).
\]
Let
\[
    \bar f
    =
    \frac{f_{\mathrm{tot}}}{|\mathcal F_{\leq N}|}
\]
be the average flux per state, and define the flux-weighted averages
\[
    \langle f_{\mathrm{in}}\rangle_{\mathrm{flux}}
    =
    \frac{\sum_{\mathbf n}f_{\mathrm{in}}(\mathbf n)^2}{f_{\mathrm{tot}}},
    \qquad
    \langle f_{\mathrm{out}}\rangle_{\mathrm{flux}}
    =
    \frac{\sum_{\mathbf n}f_{\mathrm{out}}(\mathbf n)^2}{f_{\mathrm{tot}}}.
\]

\begin{theorem}[Flux friendship paradox]
\label{thm:flux-paradox}
For any non-negative adjacency matrix \(\mathbf A\),
\[
    \langle f_{\mathrm{in}}\rangle_{\mathrm{flux}}
    \ge
    \bar f,
    \qquad
    \langle f_{\mathrm{out}}\rangle_{\mathrm{flux}}
    \ge
    \bar f.
\]
\end{theorem}

\begin{proof}
By Cauchy--Schwarz,
\[
    \left(\sum_{\mathbf n}f(\mathbf n)\right)^2
    \le
    |\mathcal F_{\leq N}|
    \sum_{\mathbf n}f(\mathbf n)^2.
\]
Apply this to \(f_{\mathrm{in}}\) and \(f_{\mathrm{out}}\), and divide by \(f_{\mathrm{tot}}\).
\end{proof}

Thus a state selected with probability proportional to its incoming or outgoing flux is, on average, more strongly connected to the reaction graph than a uniformly selected state. Along any trajectory generated by SSA, the sequence of visited states is biased toward high-flux regions; low-flux tails of the stationary distribution are correspondingly under-resolved.

\section{Numerical experiments with the \texttt{crnsim} package}
\label{sec:numerical}

The Fock-lattice formalism is implemented in the open-source Python package \texttt{crnsim}, available at
\begin{center}
    \url{https://github.com/areyesvelazquez/crnsim}.
\end{center}
    
Its main class is
\[
    \texttt{CRN(species, reactions)}
\]
which parses a list of species and reactions and builds the complex structure of the network. The principal methods are:
\begin{itemize}
    \item \texttt{build\_G(N\_total)}: returns the sparse finite-lattice generator \(\mathbf G\) on \(\mathcal F_{\leq N}\);
    \item \texttt{reactions\_to\_operator(symbolic\_rates=True)}: returns the symbolic pair \((\hat G,\hat G^\dagger)\);
    \item \texttt{cme\_sym(adjoint=False, symbolic\_rates=True)}: returns the generic CME or its adjoint as a SymPy equation;
    \item \texttt{sim\_crn(...)}: runs FLCA, SSA, mean-field ODE, moment-closure, and flux attractors, returning a data dictionary;
    \item \texttt{plot\_crn}, \texttt{plot\_crn\_overlay}, \texttt{plot\_crn\_SSAstats}: plotting routines consuming the data dictionary;
    \item \texttt{generate\_mesoscopic\_moments} and \texttt{print\_mesoscopic\_moments}: construct closed moment hierarchies.
\end{itemize}

For the FLCA update, the automatic time step is chosen as
\[
    \Delta t
    =
    \frac{0.99}{\lambda_{\max}},
    \qquad
    \lambda_{\max}
    =
    \max_{\mathbf n\in\mathcal F_{\leq N}}
    f_{\mathrm{out}}(\mathbf n),
\]
unless overridden. This ensures that the Euler matrix \(\mathbf I+\mathbf G\Delta t\) is non-negative.

We illustrate the package on two canonical CRNs: the birth--death process and the SIR model. In both cases, FLCA propagates the full probability distribution, SSA trajectories are generated, and the mean-field equations are integrated.

\subsection{Birth--death process}
\label{sec:num-bd}

Consider the two-species birth--death process
\[
    A \xrightarrow{k_1} B, \qquad B \xrightarrow{k_2} A,
\]
with \(n_A+n_B=N\) conserved. The state is described by \(n\equiv n_A\in\{0,\dots,N\}\). The generator \(\mathbf G\) is tridiagonal with entries
\[
    \mathbf G[n,n]=-(k_1 n+k_2(N-n)), \quad
    \mathbf G[n-1,n]=k_1 n, \quad
    \mathbf G[n+1,n]=k_2(N-n).
\]
We take \(N=50\), \(k_1=0.09\), \(k_2=0.01\), and \(\Delta t=10^{-1}\). The stationary distribution is the Binomial
\[
    \pi(n)
    =
    \binom{N}{n}p^n(1-p)^{N-n},
    \qquad
    p
    =
    \frac{k_2}{k_1+k_2}
    =
    0.1.
\]

\begin{figure}[H]
    \centering
    \includegraphics[width=\linewidth]{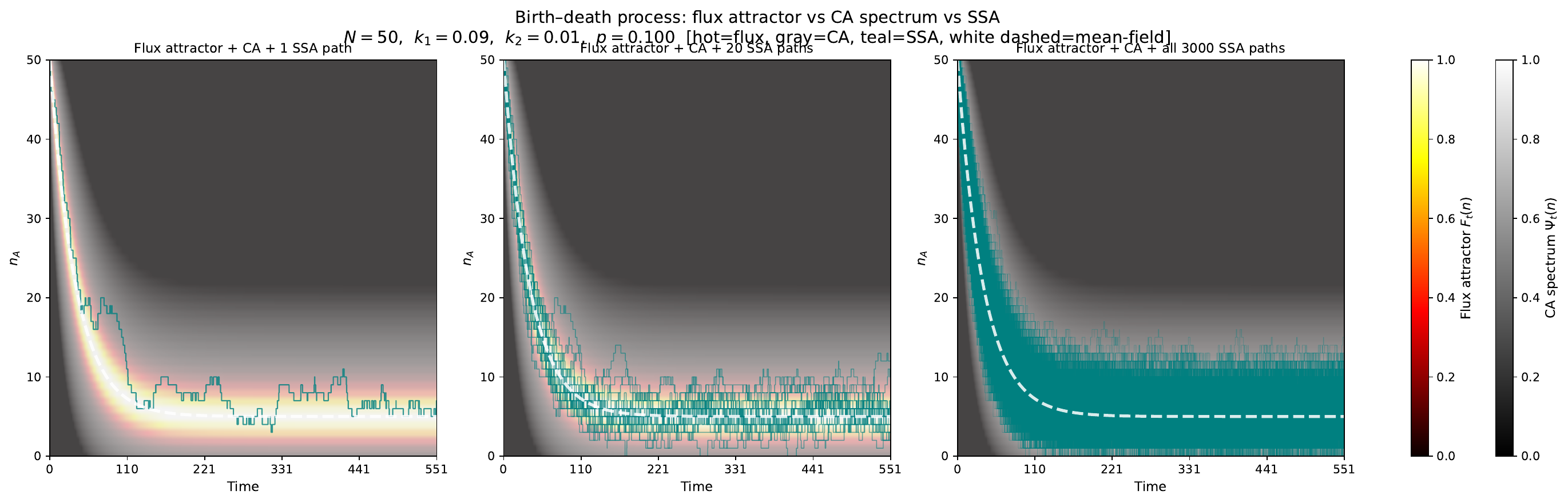}
    \caption{Birth--death process (\(N=50\), \(k_1=0.09\), \(k_2=0.01\), \(p=0.1\)). The background shows the FLCA distribution (grey) and the flux attractor \(\pi_t(n) f_{\mathrm{out}}(n)\) (hot). Teal curves are SSA trajectories: (left) one, (middle) twenty, (right) three thousand. The white dashed curve is the mean-field solution.}
    \label{fig:bd-time}
\end{figure}

Figure~\ref{fig:bd-time} shows the time evolution. A single SSA trajectory wanders through the high-flux band, whereas the FLCA distribution retains weight in the low-flux tails. As the number of SSA trajectories increases, they cluster in the high-flux region, while the FLCA distribution remains spread.

\begin{figure}[H]
    \centering
    \includegraphics[width=\linewidth]{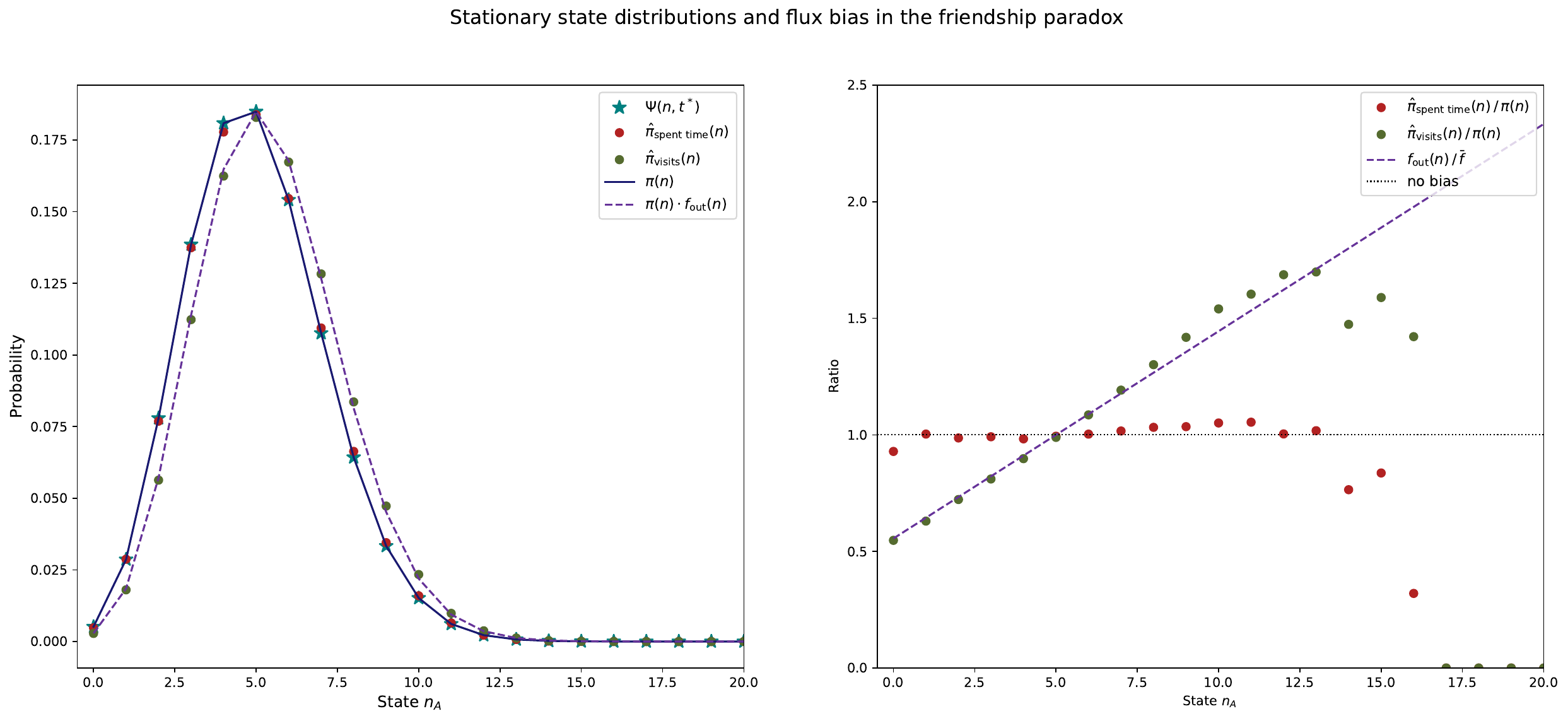}
    \caption{Stationary distributions and flux bias for the birth--death process. \textbf{Left:} FLCA distribution, SSA time-averaged histogram, and SSA jump histogram compared with \(\pi(n)\) and the flux-weighted distribution. \textbf{Right:} Ratios to \(\pi(n)\).}
    \label{fig:bd-stationary}
\end{figure}

Figure~\ref{fig:bd-stationary} confirms that the FLCA distribution and the SSA time-averaged histogram match the stationary Binomial, whereas the SSA jump histogram is flux-tilted. The visit ratio follows \(f_{\mathrm{out}}(n)/\bar f\), in agreement with the friendship paradox.

\subsection{SIR model}
\label{sec:num-sir}

\begin{figure}[H]
    \centering
    \includegraphics[width=\linewidth]{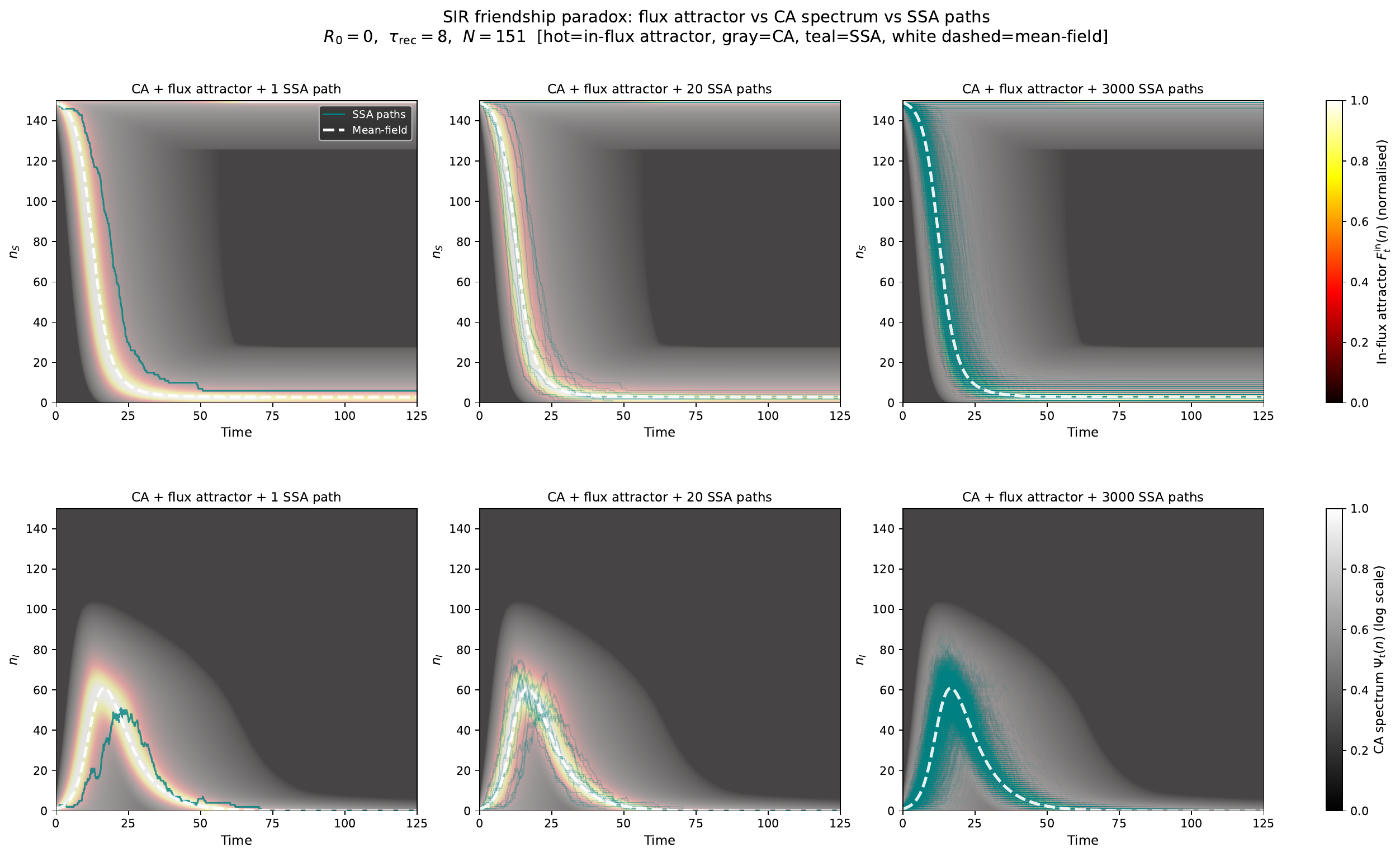}
    \caption{SIR model (\(R_0=4\), \(\tau_{\mathrm{rec}}=8\), \(N=151\)). Each panel overlays the time-dependent influx attractor (hot), the FLCA distribution (grey, log scale), SSA trajectories (teal), and the mean-field solution (white dashed). Top row: susceptibles; bottom row: infected. Columns correspond to 1, 20, and 3000 SSA paths.}
    \label{fig:sir-influx}
\end{figure}

The SIR epidemiological model \cite{kermack1927} is defined by
\[
    \mathcal S=\{S_S,S_I,S_R\},
    \qquad
    \mathcal R=
    \{
        S_I+S_S \xrightarrow{r_1} 2S_I,
        \
        S_I \xrightarrow{r_2} S_R
    \}.
\]
The total population \(n_S+n_I+n_R=N\) is conserved. The coefficient reaction operator is
\[
    \hat G_{\mathrm{SIR}}
    =
    r_1
    \hat P_{S,I}
    \left(
        \hat X_{2I}-\hat X_{S,I}
    \right)
    +
    r_2
    \hat P_I
    \left(
        \hat X_R-\hat X_I
    \right).
\]
We take \(N=151\), \(\tau_{\mathrm{rec}}=8\), and \(R_0=4\). Thus \(r_1=R_0/[\tau_{\mathrm{rec}}(N-1)]\) and \(r_2=1/\tau_{\mathrm{rec}}\). The initial state is \((n_S,n_I,n_R)=(149,1,0)\) and \(\Delta t=10^{-2}\).

Figure~\ref{fig:sir-influx} shows the time evolution. The FLCA distribution (grey) is broad, while SSA trajectories (teal) cluster in the high-influx band. The mean-field solution (white dashed) sits at the centre of the high-flux attractor.

\begin{figure}[H]
    \centering
    \begin{subfigure}{\linewidth}
        \centering
        \includegraphics[width=0.6\linewidth]{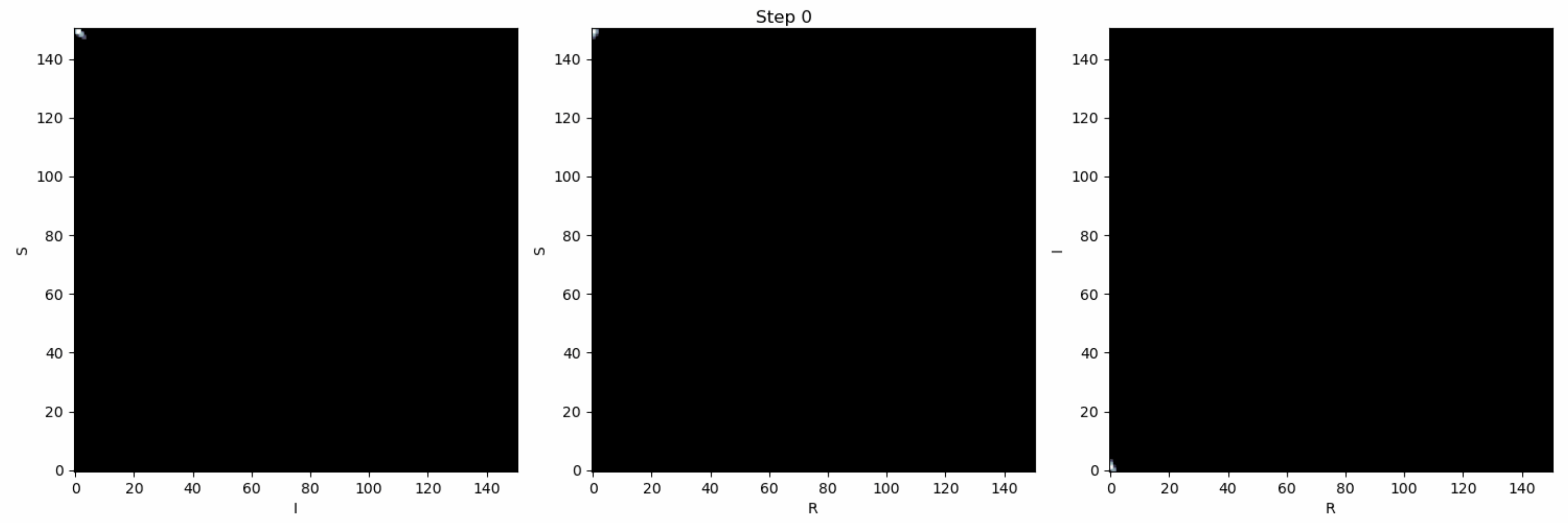}
        \caption{\(t=0\)}
    \end{subfigure}
    \\[1ex]
    \begin{subfigure}{\linewidth}
        \centering
        \includegraphics[width=0.6\linewidth]{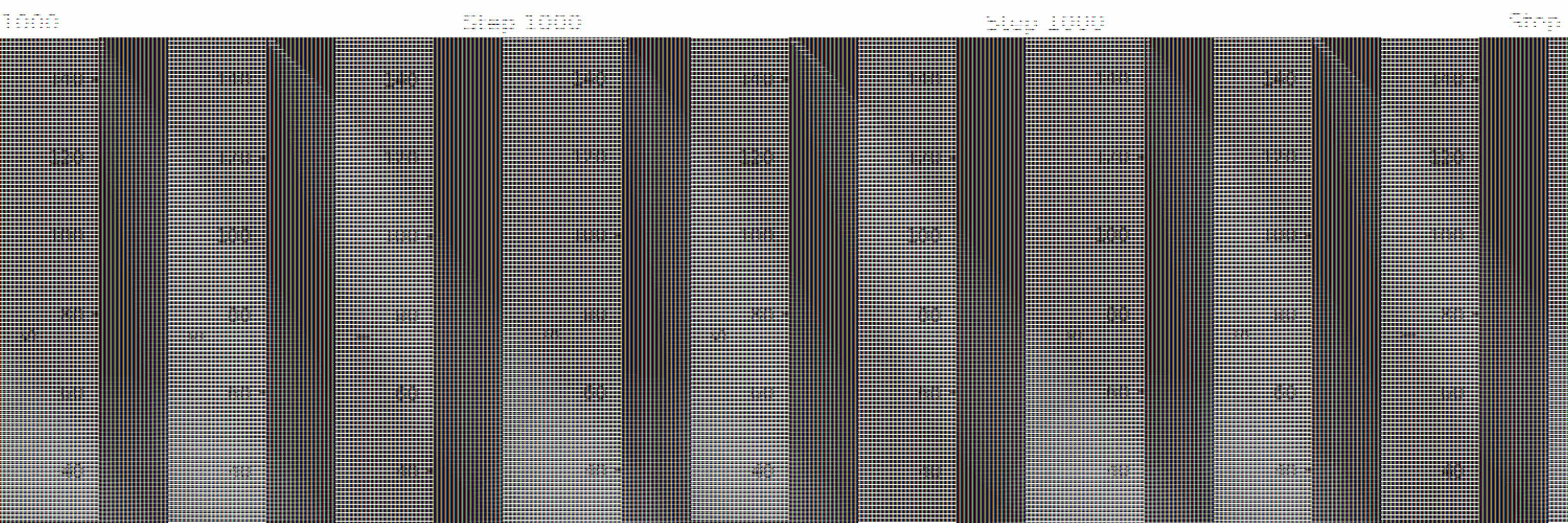}
        \caption{\(t=10\)}
    \end{subfigure}
    \\[1ex]
    \begin{subfigure}{\linewidth}
        \centering
        \includegraphics[width=0.6\linewidth]{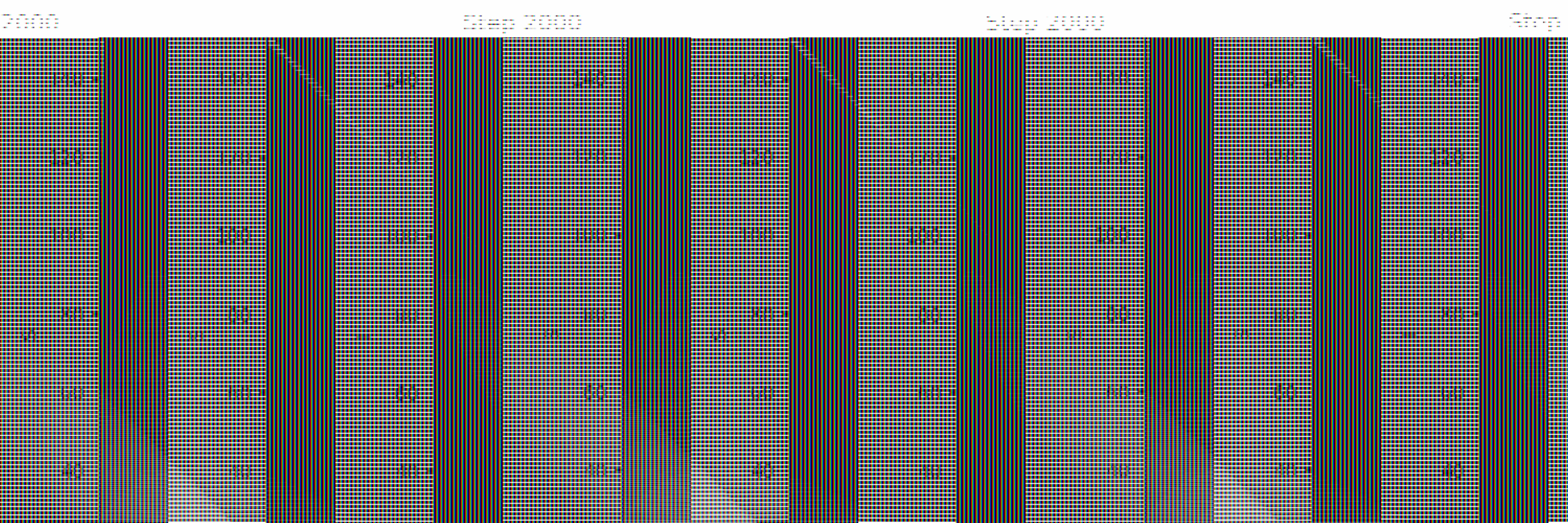}
        \caption{\(t=20\)}
    \end{subfigure}
    \caption{Snapshots of the SIR FLCA distribution on the \((n_S,n_I)\) plane.}
    \label{fig:sir-snapshots}
\end{figure}

Figure~\ref{fig:sir-snapshots} shows snapshots of the FLCA distribution on the \((n_S,n_I)\) plane. The distribution starts as a delta, spreads along the epidemic trajectory, and eventually concentrates on recovered states.

\begin{figure}[H]
    \centering
    \includegraphics[width=0.9\linewidth]{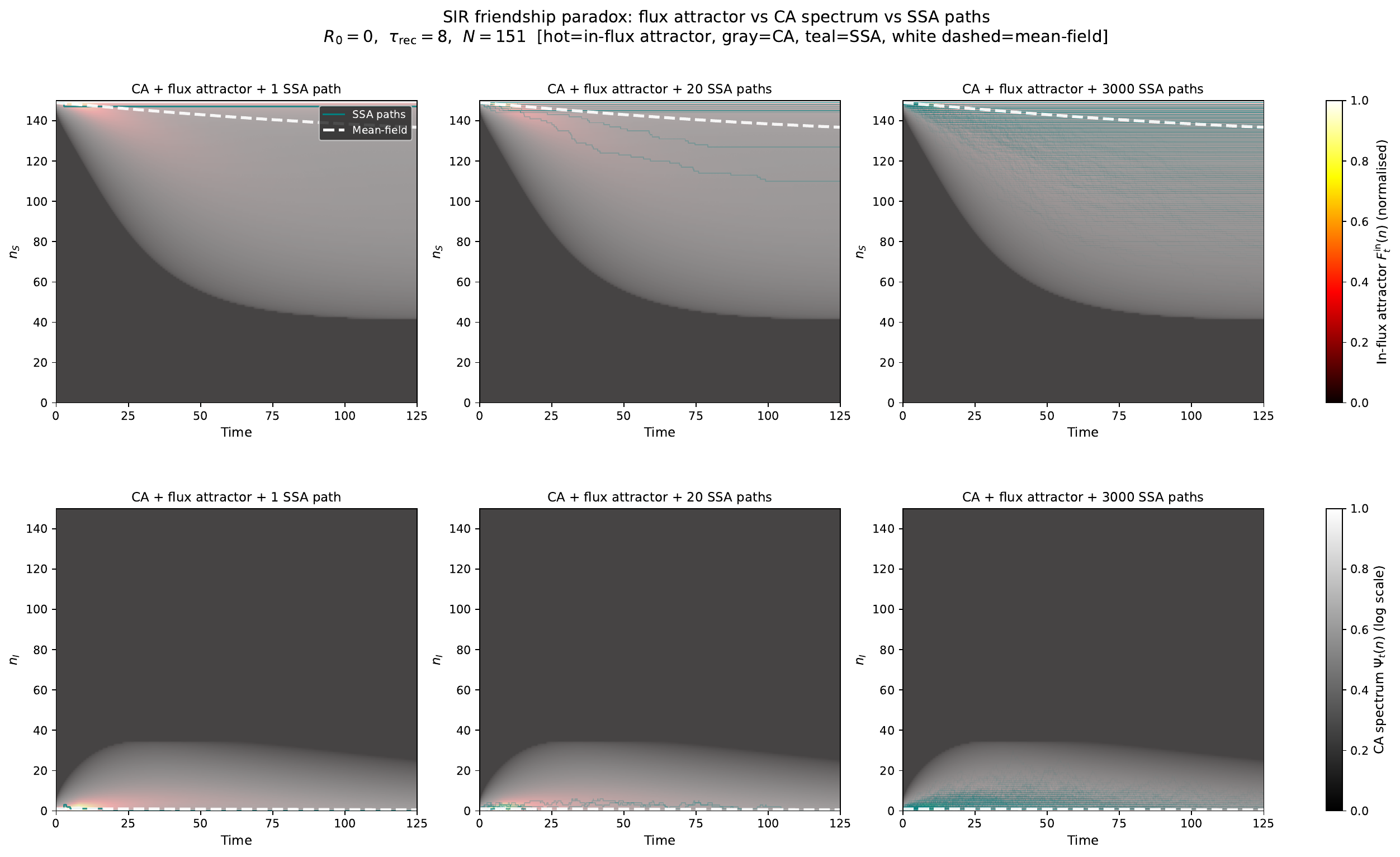}
    \caption{SIR model near criticality (\(R_0=1.01\), \(\tau_{\mathrm{rec}}=8\), \(N=151\)). Same layer structure as Figure~\ref{fig:sir-influx}.}
    \label{fig:sir-critical}
\end{figure}

Near criticality (\(R_0=1.01\), Figure~\ref{fig:sir-critical}), the FLCA distribution is much broader than the SSA band, and even three thousand SSA trajectories cluster tightly around the mean-field solution. The rare large-outbreak tails remain invisible to SSA but are captured by FLCA.

\section{Conclusions}
\label{sec:conclusions}
We have developed the Fock--Lattice Cellular Automaton (FLCA) framework, an exact operator representation of the chemical master equation on a finite configuration lattice. The framework is built from first principles, starting with single-particle states and progressing through symmetrised multi-particle states to an occupation-number representation on the Fock lattice \(\mathcal F_{\leq N}\). On this lattice we defined two dual sets of ladder operators, derived their algebra, adjoints, and normal-ordered products, and related them to observables and coherent states.

The central object of the computational framework is the coefficient generator \(\mathbf G\), a weighted graph Laplacian on \(\mathcal F_{\leq N}\). From this generator we derived the chemical master equation, the Kolmogorov forward and backward equations, Gillespie's stochastic simulation algorithm, finite-state projection, and the deterministic rate equations in the thermodynamic limit. The law of mass action emerged from the macroscopic scaling of the propensities.

The graph structure of \(\mathbf G\) gives a chemical-reaction-network analogue of the friendship paradox: trajectory-based methods bias toward high-flux states, leaving low-flux tails inaccessible. The FLCA, by propagating the full probability distribution through the local Euler update \(\mathbf I+\mathbf G\Delta t\), resolves these tails. The companion package \texttt{crnsim} implements the formalism and provides a practical realisation of all theoretical results. Future directions include higher-order integrators, sparse and adaptive lattice methods, spatially extended reaction--diffusion systems, and the spectral theory of \(\mathbf G\).

Finally, because the FLCA update \(\Psi(k\Delta t)=U_1^k\Psi(0)\) with \(U_1=\mathbf I+\mathbf G\Delta t\) generates a sequence of vectors lying in the Krylov subspace
\[
    \mathcal K_{k+1}(\mathbf G,\Psi_0)
    =
    \operatorname{span}
    \left\{
    \Psi_0,
    \mathbf G\Psi_0,
    \dots,
    \mathbf G^k\Psi_0
    \right\},
\]
the FLCA iteration is naturally of Krylov form. This suggests a hybrid FLCA-FSP scheme: the same iterates that propagate the full probability distribution can be used as a basis for a Rayleigh–Ritz approximation of the generator spectrum. One would thereby recover the dominant eigenvalues, spectral gap, and metastable modes of \(\mathbf G\) as a by-product of the cellular-automaton update, combining the local interpretability of FLCA with the global spectral information usually obtained from FSP or other standard Krylov methods.

\section*{Acknowledgements}
The author thanks Stefan G\"uttel for reading earlier drafts of this paper and for his encouragement throughout this project.

\pagebreak
\appendix

\section{From labelled particles to occupation-number states}
\label{app:symmetrisation}

This appendix provides the detailed derivation of the symmetric occupation-number basis and its inner product.

Let \(\mathcal H\simeq\mathbb R^M\) be the single-particle Hilbert space with orthonormal basis \(\{\ket{\mathbf e_\omega}\}_{\omega=1}^M\). For \(N\) labelled particles, the \(N\)-particle space is \(\mathcal H^{\otimes N}\) with product basis
\[
    \ket{\mathbf e_{\boldsymbol\omega}}
    =
    \bigotimes_{i=1}^{N}\ket{\mathbf e_{\omega_i}},
    \qquad
    \boldsymbol\omega=(\omega_1,\dots,\omega_N)\in\Omega^N.
\]
The symmetrisation operator is
\[
    \mathcal S[\ket{\mathbf e_{\boldsymbol\omega}}]
    =
    \frac{1}{N!}\sum_{\pi\in\mathrm{Sym}_N}
    \ket{\mathbf e_{\pi[\boldsymbol\omega]}},
\]
where \(\pi[\boldsymbol\omega]=(\omega_{\pi(1)},\dots,\omega_{\pi(N)})\).

The occupation-number mapping is
\[
    \mathbf n(\boldsymbol\omega)
    =
    (n_1(\boldsymbol\omega),\dots,n_M(\boldsymbol\omega)),
    \qquad
    n_\omega(\boldsymbol\omega)
    =
    \bigl|\{i:\omega_i=\omega\}\bigr|.
\]
The orbit with occupation vector \(\mathbf n\) is
\[
    \widetilde{\boldsymbol\omega}_{\mathbf n}
    =
    \{\boldsymbol\omega\in\Omega^N:\mathbf n(\boldsymbol\omega)=\mathbf n\}.
\]
Each orbit has size \cite{armstrong1988groups}
\[
    |\widetilde{\boldsymbol\omega}_{\mathbf n}|
    =
    \frac{N!}{\prod_{\omega=1}^{M}n_\omega!}.
\]

Define the unnormalised occupation-number ket
\[
    \ket{\mathbf e_{\mathbf n}}
    =
    \sum_{\boldsymbol\omega\in\widetilde{\boldsymbol\omega}_{\mathbf n}}
    \ket{\mathbf e_{\boldsymbol\omega}}.
\]
Using the orthonormality of the labelled basis,
\[
    \braket{\mathbf e_{\mathbf n'}|\mathbf e_{\mathbf n}}
    =
    \sum_{\boldsymbol\omega'\in\widetilde{\boldsymbol\omega}_{\mathbf n'}}
    \sum_{\boldsymbol\omega\in\widetilde{\boldsymbol\omega}_{\mathbf n}}
    \braket{\mathbf e_{\boldsymbol\omega'}|\mathbf e_{\boldsymbol\omega}}
    =
    |\widetilde{\boldsymbol\omega}_{\mathbf n}\cap\widetilde{\boldsymbol\omega}_{\mathbf n'}|.
\]
The intersection is empty unless \(\mathbf n'=\mathbf n\), and equals the orbit size if \(\mathbf n'=\mathbf n\). Hence
\[
    \braket{\mathbf e_{\mathbf n'}|\mathbf e_{\mathbf n}}
    =
    \frac{N!}{\prod_{\omega=1}^{M}n_\omega!}\,\delta_{\mathbf n',\mathbf n}.
\]
With explicit sector labels \(k=|\mathbf n|\) and \(k'=|\mathbf n'|\), this is exactly
\[
    \braket{\mathbf e_{\mathbf n'}^{(k')}|\mathbf e_{\mathbf n}^{(k)}}
    =
    \frac{k!}{\prod_{\omega=1}^{M}n_\omega!}\,\delta_{\mathbf n',\mathbf n}\,\delta_{k',k}.
\]

To obtain the state vector, symmetrise the product state:
\[
    \ket{\boldsymbol\Psi(t)}
    =
    \mathcal S\left[\ket{\mathbf p^{\otimes N}(t)}\right]
    =
    \frac{1}{N!}\sum_{\pi}\sum_{\boldsymbol\omega}
    p_{\boldsymbol\omega}(t)
    \ket{\mathbf e_{\pi[\boldsymbol\omega]}}.
\]
Grouping by orbits and using permutation invariance gives
\[
    \ket{\boldsymbol\Psi(t)}
    =
    \sum_{\mathbf n}
    |\widetilde{\boldsymbol\omega}_{\mathbf n}|
    \left(
    \prod_\omega p_\omega(t)^{n_\omega}
    \right)
    \frac{1}{|\widetilde{\boldsymbol\omega}_{\mathbf n}|}
    \sum_{\boldsymbol\omega\in\widetilde{\boldsymbol\omega}_{\mathbf n}}
    \ket{\mathbf e_{\boldsymbol\omega}}
    =
    \sum_{\mathbf n}
    \left(
    \prod_\omega p_\omega(t)^{n_\omega}
    \right)
    \ket{\mathbf e_{\mathbf n}}.
\]
Finally, the full state is
\[
    \ket{\boldsymbol\Psi(t)}
    =
    \frac{1}{N+1}\sum_{\mathbf n\in\mathcal F_{\leq N}}
    p^{(k(\mathbf n))}(\mathbf n)
    \ket{\mathbf e_{\mathbf n}^{(k(\mathbf n))}}.
\]

\section{Derivation of coefficient and basis adjoint operators}
\label{app:coeff-adjoint}

We verify the adjoint actions stated in Propositions~\ref{prop:coeff-adjoints} and~\ref{prop:basis-adjoints}.

\subsection{Coefficient adjoints}

The adjoint \(\hat p_\omega^\dagger\) is defined by
\[
    \braket{\hat p_\omega^\dagger\Phi|\Psi}
    =
    \braket{\Phi|\hat p_\omega\Psi}
\]
for all \(\Phi,\Psi\) in the flat inner product. Using
\[
    \hat p_\omega\Psi(\mathbf n)
    =
    (n_\omega+1)\Psi(\mathbf n+\mathbf e_\omega),
\]
we write
\[
    \braket{\Phi|\hat p_\omega\Psi}
    =
    \sum_{\mathbf n}\Phi(\mathbf n)(n_\omega+1)\Psi(\mathbf n+\mathbf e_\omega).
\]
Shifting \(\mathbf m=\mathbf n+\mathbf e_\omega\), we get
\[
    \sum_{\mathbf m}m_\omega\Phi(\mathbf m-\mathbf e_\omega)\Psi(\mathbf m)
    =
    \braket{\hat p_\omega^\dagger\Phi|\Psi}.
\]
Thus
\[
    \hat p_\omega^\dagger\Phi(\mathbf n)
    =
    n_\omega\Phi(\mathbf n-\mathbf e_\omega).
\]
Similarly,
\[
    \hat x_\omega^\dagger\Phi(\mathbf n)
    =
    \Phi(\mathbf n+\mathbf e_\omega).
\]

\subsection{Basis adjoints}

Using the occupation-number inner product, the same adjoint condition yields
\[
    \hat a_\omega^\dagger\ket{\mathbf e_{\mathbf n}^{(k)}}
    =
    \ket{\mathbf e_{\mathbf n-\mathbf e_\omega}^{(k-1)}},
\]
and
\[
    \hat b_\omega^\dagger\ket{\mathbf e_{\mathbf n}^{(k)}}
    =
    (n_\omega+1)\ket{\mathbf e_{\mathbf n+\mathbf e_\omega}^{(k+1)}}.
\]
The computation follows the pattern of the coefficient adjoints, but with the multinomial inner product.

\section{Verification of the coefficient reaction operator matrix elements}
\label{app:reaction-matrix}

In this appendix we verify the two coefficient actions stated in Theorem~\ref{thm:combinatorial-propensity}. Recall
\[
    \hat P_i
    =
    \prod_{\omega}[\hat p_\omega]^{Q_{\omega,i}},
    \qquad
    \hat X_i
    =
    \prod_{\omega}[\hat x_\omega]^{Q_{\omega,i}}.
\]
For the diagonal action,
\[
    \hat X_i\Psi_t^{(k)}(\mathbf n)
    =
    \Psi_t^{(k-\kappa_i)}(\mathbf n-\mathbf q_i).
\]
Applying \(\hat P_i\) gives
\[
    \hat P_i\hat X_i\Psi_t^{(k)}(\mathbf n)
    =
    \left[
        \prod_{\omega}
        \frac{n_\omega!}{(n_\omega-Q_{\omega,i})!}
    \right]
    \Psi_t^{(k)}(\mathbf n).
\]
Division by \(\prod_\omega Q_{\omega,i}!\) yields
\[
    h_i(\mathbf n)\Psi_t^{(k)}(\mathbf n).
\]

For the off-diagonal action,
\[
    \hat X_j\Psi_t^{(k)}(\mathbf n)
    =
    \Psi_t^{(k-\kappa_j)}(\mathbf n-\mathbf q_j).
\]
Applying \(\hat P_i\) to this gives
\[
    \hat P_i\hat X_j\Psi_t^{(k)}(\mathbf n)
    =
    \left[
        \prod_{\omega}
        \frac{(n_\omega-Q_{\omega,j}+Q_{\omega,i})!}{(n_\omega-Q_{\omega,j})!}
    \right]
    \Psi_t^{(k-\Delta\kappa_{ij})}(\mathbf n-\Delta\mathbf q_{ij}).
\]
Division by \(\prod_\omega Q_{\omega,i}!\) gives
\[
    h_i(\mathbf n-\Delta\mathbf q_{ij})
    \Psi_t^{(k-\Delta\kappa_{ij})}(\mathbf n-\Delta\mathbf q_{ij}),
\]
since
\[
    \binom{n_\omega-\Delta q_{\omega,ij}}{Q_{\omega,i}}
    =
    \frac{(n_\omega-Q_{\omega,j}+Q_{\omega,i})!}{Q_{\omega,i}!(n_\omega-Q_{\omega,j})!}.
\]

\pagebreak

\bibliographystyle{plain}
\bibliography{bib}

\end{document}